\documentclass[11pt]{article}
\usepackage[a4paper,margin=1in]{geometry}
\usepackage{amsmath,amssymb,amsthm,mathtools,bm}
\usepackage{booktabs,array}
\usepackage{microtype}
\usepackage{hyperref}
\usepackage[nameinlink,capitalise]{cleveref}
\usepackage{authblk}
\usepackage{tabularx}
\newcolumntype{P}[1]{>{\raggedright\arraybackslash}p{#1}}
\newcolumntype{Y}{>{\raggedright\arraybackslash}X}

\hypersetup{colorlinks=true,citecolor=blue,linkcolor=blue,urlcolor=blue}

\theoremstyle{definition}
\newtheorem{definition}{Definition}[section]
\theoremstyle{plain}

\newtheorem{lemma}[definition]{Lemma}
\newtheorem{proposition}[definition]{Proposition}
\newtheorem{theorem}[definition]{Theorem}

\theoremstyle{remark}
\newtheorem{remark}[definition]{Remark}

\newcommand{\cA}{\mathcal A}
\newcommand{\cB}{\mathcal B}
\newcommand{\cC}{\mathcal C}
\newcommand{\cE}{\mathcal E}

\newcommand{\cG}{\mathcal G}
\newcommand{\cH}{\mathcal H}
\newcommand{\cI}{\mathcal I}
\newcommand{\cL}{\mathcal L}
\newcommand{\cM}{\mathcal M}
\newcommand{\cP}{\mathcal P}
\newcommand{\cQ}{\mathcal Q}
\newcommand{\cR}{\mathcal R}
\newcommand{\cS}{\mathcal S}
\newcommand{\cU}{\mathcal U}
\newcommand{\cV}{\mathcal V}
\newcommand{\cX}{\mathcal X}
\newcommand{\cY}{\mathcal Y}
\newcommand{\cZ}{\mathcal Z}
\newcommand{\cW}{\mathcal W}

\newcommand{\cN}{\mathcal N}

\newcommand{\Idop}{\operatorname{Id}}
\newcommand{\tprod}{\mathbin{\ast}}
\newcommand{\ttran}{\mathsf T}
\newcommand{\R}{\mathbb R}
\newcommand{\C}{\mathbb C}
\newcommand{\E}{\mathbb E}
\newcommand{\op}{\mathrm{op}}
\newcommand{\rank}{\operatorname{rank}}
\newcommand{\bcirc}{\operatorname{bcirc}}
\newcommand{\bdiag}{\operatorname{bdiag}}
\newcommand{\fold}{\operatorname{fold}}
\newcommand{\unfold}{\operatorname{unfold}}
\newcommand{\fft}{\operatorname{fft}}
\newcommand{\diag}{\operatorname{diag}}

\newcommand{\trank}{\operatorname{rank}_{\mathrm t}}
\newcommand{\snorm}[1]{\left\lVert #1\right\rVert_{t\text{-}\op}}

\title{Local Convergence Rate of Factorized Gradient Descent \\ for Overparameterized Low-Tubal-Rank Tensor Sensing%
\thanks{Liping Zhang is supported by the National Natural Science Foundation of China under Grant No.~12571323.}}

\author[1]{Yongjun Chen}
\author[1]{Liping Zhang\thanks{Corresponding author.
E-mail: lipingzhang@mail.tsinghua.edu.cn}}

\affil[1]{%
Department of Mathematical Sciences, Tsinghua University,\\
Beijing 100084, China\\
E-mail: yongjun-24@mails.tsinghua.edu.cn;\
lipingzhang@mail.tsinghua.edu.cn
}

\begin{document}
\maketitle

\begin{abstract}
This paper studies the factorized gradient descent (FGD) for recovering a tensor with low tubal rank $r$ from noisy linear measurements. 
To avoid costly tensor singular value decomposition, a widely used strategy to solve low rank tensor recovery is to decompose the target tensor into small factors, and then FGD is a commonly applied algorithm for the resulting problem. However, this approach typically requires a prior rank estimate and only a loose rank estimate may available in practice, motivating convergence behavior analysis of FGD under overparameterization. While the local convergence rate of FGD has been characterized under T-PSD setting for low-tubal-rank tensor sensing, it remains unresolved in the asymmetric case. In this paper, we prove that FGD achieves a t-spectral-norm reconstruction error  $\snorm{\cL_t\tprod\cR_t^{\ttran}-\cX^\star}$  of sublinear order $O((\eta t+1/\underline{\sigma})^{-1})$ until the statistical error is reached, where $\eta$ is the step size, and $\underline{\sigma}$ is the smallest nonzero singular value across the target Fourier slices. Moreover, an overparameterized population trajectory attains the $\Theta(1/t)$ rate. Specifically, if every Fourier slice of target tensor has rank $r$ and the rank estimate is exact, the iteration decays geometrically.
\end{abstract}

\par\smallskip

\par

\section{Introduction}
Tensors provide a natural representation of multiway data, including
color images \cite{lu2020trpca},
hyperspectral images \cite{chang2020weighted},
and video sequences \cite{zhang2014novel},
while preserving their spatial, channel, spectral, or temporal organization, depending on the data modality. Although these data may contain a large number of entries, their correlations often motivate low-rank tensor models. Many practical problems can be transformed into low-rank tensor recovery problems, including image inpainting \cite{zhang2017completion,gilman2022grassmannian}, hyperspectral image restoration and compression \cite{chang2020weighted,wang2017compressive}, video completion \cite{zhang2014novel}, video background modeling \cite{cao2016total} and so on.

In this paper we consider the low-rank tensor sensing, the goal is to recover an
unknown tensor
$\mathcal{X}^{\star}\in\mathbb{R}^{d_1\times d_2\times d_3}$
from noisy linear measurements \cite{zhang2020rip,liu2024fgd}. We write these measurements as
\begin{equation}
    y_i= \langle \mathcal{A}_i,\mathcal{X}^{\star}\rangle + \varepsilon_i,
    \quad i=1,\ldots,n,
    \label{eq:intro-tensor-sensing}
\end{equation}
where
$\mathcal{A}_i\in\mathbb{R}^{d_1\times d_2\times d_3}$
are known sensing tensors,
$\langle\cdot,\cdot\rangle$ denotes the Frobenius inner product,
and $\varepsilon_i$ represents measurement noise.

Unlike matrix rank, different tensor decomposition gives a distinct definition of rank \cite{kolda2009tensor}. Examples include canonical polyadic (CP) rank \cite{carroll1970analysis}, Tucker rank \cite{tucker1966some}, tensor-train rank \cite{oseledets2011tensor}, and tubal rank \cite{kilmer2011factorization,kilmer2013operators}. In this work, we adopt the tensor singular value decomposition (t-SVD) framework induced by the tensor-tensor product (t-product). The t-product converts tensor multiplication into block-circulant matrix multiplication, or equivalently into slice-wise matrix multiplication after a discrete Fourier transform. Consequently, a tensor
$\mathcal{X}\in\mathbb{R}^{d_1\times d_2\times d_3}$ admits the factorization $\mathcal{X}=\mathcal{U} * \mathcal{S} * \mathcal{V}^{\mathsf T}$, where $*$ denotes the t-product, $\mathcal{S}$ is f-diagonal, $\mathcal{U}$ and $\mathcal{V}$ are t-orthogonal tensors. The associated tubal rank is the number of nonzero diagonal tubes in the standard t-SVD and satisfies $\operatorname{rank}_{t}(\mathcal{X})=\max_{1\leq\ell\leq d_3}\rank(\widehat X^{(\ell)})$, where $\widehat X^{(\ell)}$ is the $\ell$-th Fourier slice. The t-SVD provides an Eckart--Young-type approximation guarantee \cite[Theorem~4.3]{kilmer2011factorization} and a tensor with tubal rank at most $r$ admits a factorization $\mathcal{X}=\mathcal{L}*\mathcal{R}^{\mathsf T}$, with $\mathcal{L}\in\mathbb{R}^{d_1\times r\times d_3}$ and $\mathcal{R}\in\mathbb{R}^{d_2\times r\times d_3}$. These approximation and factorization properties, together with existing recovery guarantees \cite{zhang2017completion,lu2018gaussian}, motivate our use of the t-SVD framework for studying low-tubal-rank tensor sensing.

Within the framework of t-SVD, it supports a well-developed convex recovery theory. The tensor nuclear norm induced by the t-product is the convex envelope of the tensor average rank on the t-spectral unit ball \cite{lu2020trpca}, which has been used to
analyze tensor completion \cite{zhang2017completion}, exact recovery from Gaussian measurements \cite{lu2018gaussian}, and stable recovery under tensor restricted-isometry conditions \cite{zhang2020rip}. Despite their strong empirical performance and theoretical guarantees, convex methods for low-rank tensor recovery typically require repeated t-SVD or proximal steps, which is time-consuming for high dimension.

A lower-cost alternative is to parameterize the unknown as $\cX=\cL\tprod\cR^{\ttran}$ and optimize directly over the two small factors.
This strategy inherits its motivation from nonconvex matrix recovery under Burer-Monteiro (BM) method \cite{burer2003nonlinear}. A commonly employed algorithm for solving this problem is factorized gradient descent. While factorization reduces memory and per-iteration costs, it requires an a prior estimate of the true tubal rank of the tensor. In most practical scenarios, only a loose (overestimated) estimate is available. Therefore, analyzing the theoretical guarantees for low-tubal-rank tensor sensing problems with an overestimated rank is a crucial research direction. The overspecification increases modeling flexibility but also introduces redundant directions with degenerate local curvature near a low-rank solution, thereby posing significant challenges for theoretical analysis. Liu et al. \cite{liu2024fgd} analyzed the convergence rates of FGD for overestimated noisy T-PSD low-tubal-rank tensor sensing. However, the convergence rate for the general asymmetric case remains an open question.

Since in the asymmetric setting, for any invertible and dimension-matched third-order tensor $\cQ$, the factorizations $(\cL,\cR)$ and $(\cL\cQ,\cR\cQ^{-\ttran})$ represent the same tensor. To this end by balancing these two factor tensors, we introduce a balancing term defined as $\frac{1}{8}\|\cL^{\ttran}\cL-\cR^{\ttran}\cR\|_F^2$. In this paper, we provide a local convergence rate analysis for the factorized gradient descent applied to overparameterized asymmetric low-tubal-rank tensor sensing with balancing.
 
\subsection{The low-tubal-rank tensor sensing model with balancing}

Let the target in \eqref{eq:intro-tensor-sensing} have tubal rank $r$. For a factor width $k\ge r$, consider

\begin{equation}
\min_{\substack{
\cL\in\R^{d_1\times k\times d_3}\\
\cR\in\R^{d_2\times k\times d_3}}}
\Phi_n(\cL,\cR)
:=
\frac{1}{2n}\sum_{i=1}^n
\bigl(
\langle\cA_i,\cL\tprod\cR^{\ttran}\rangle-y_i
\bigr)^2
+\frac18
\bigl\|
\cL^{\ttran}\tprod\cL-
\cR^{\ttran}\tprod\cR
\bigr\|_F^2.
\label{eq:intro-objective}
\end{equation}
Factorized gradient descent updates the two factors simultaneously with a common constant step size. We study the local convergence rate at which the product $\cL_n\tprod\cR_n^{\ttran}$ approaches the target tensor and the statistic accuracy attainable under measurement noise when $k>r$.

The choice of balancing coefficient in \eqref{eq:intro-objective} is structural. With
$\cZ= \begin{bmatrix} \cL\\ \cR
\end{bmatrix}$ and  $\cC^\star=
\begin{bmatrix} 0&\cX^\star\\
(\cX^\star)^{\ttran}&0 \end{bmatrix}$,
the population objective satisfies \[ \Phi(\cL,\cR):=\E \Phi_n(\cL,\cR) = \frac18 \bigl\| \cZ\tprod\cZ^{\ttran}-2\cC^\star \bigr\|_F^2 -\frac12\|\cX^\star\|_F^2. \] With this lifting, we can decompose every Fourier slice of iterates into positive, negative, and null spectral subspaces induced by $\cX^\star$. These subspaces play an important role in convergence rate analysis.

\subsection{Main results and contributions}

\begin{enumerate}
\item \textbf{Local recovery rates under noise.}
Under a sufficiently close starting point, a step size
$\eta\lesssim1/\overline\sigma$, and the spectral-to-spectral tensor restricted-isometry condition $\delta_{2k}^{\mathrm S}\lesssim\frac1\kappa$,
we prove
\[
\snorm{
\cL_t\tprod\cR_t^{\ttran}-\cX^\star
}
\lesssim
\max\left\{
\frac{1}{\eta t+1/\underline\sigma},
\kappa\snorm{\cW_n}
\right\},
\quad
\cW_n:=\frac1n\sum_{i=1}^n\varepsilon_i\cA_i.
\] The relevant parameters can be referred to Definition \ref{ass:gap} and \ref{def:s2s}. 
Here $\kappa\snorm{\cW_n}$ represents the statistic error.
Moreover, when $k>r$, a structured population trajectory whose product error has rate $\Theta\!\left(\frac{1}{\eta t}\right)$, which shows that the general $O(1/t)$ local rate is tight.
\item \textbf{An estimate for statistic error.}
Under the sub-Gaussian sampling model in \eqref{eq:model}, let $D_\zeta=d_1+d_2+\log(d_3/\zeta)$. If $n\ge\bar C D_\zeta$, then with probability at least $1-\zeta$,
\[
\snorm{\cW_n}
\lesssim
\sigma
\sqrt{\frac{d_3(d_1+d_2+\log(\frac{d_3}{\zeta})}{n}}.
\]
The noise condition in Theorem~\ref{thm:main} holds on the same event if, in addition,
\[
 n\ge C_K\frac{\kappa^2\sigma^2}{\underline\sigma^2}
d_3\bigl(d_1+d_2+\log(d_3/\zeta)\bigr).
\]

\item \textbf{Origin of the convergence rate.} We derive recursions for six Gram blocks associated with the positive, negative, and null spectral subspaces of each Fourier slice induced by the target tensor. We show that the product error $\snorm{
\cL_t\tprod\cR_t^{\ttran}-\cX^\star
}$ can be bounded by this six Gram blocks. By studing the dynamics of the recursions of six Gram blocks, we found that the five blocks involving the first two subspaces possess linear restoring terms, whereas the pure null-space block contracts only through a quadratic self-interaction, resulting a sublinear convergence, which plays a dominate impact on the convergence rate of FGD.
\end{enumerate}

\subsection{Related work}
Among convex approaches, Lu et al.\ \cite{lu2018gaussian} introduced a t-SVD-based tensor nuclear norm, formulated low-rank tensor completion as a tensor nuclear norm minimization problem, and established an exact recovery guarantee in the noiseless setting under tensor incoherence conditions. Subsequently, the tensor restricted isometry property was introduced to provide stable recovery guarantees for noisy measurements \cite{zhang2020rip}, while random ensembles satisfying the Frobenius t-RIP were studied in \cite{zhang2021trip}. Despite their strong empirical performance and theoretical guarantees, convex methods for low-rank tensor recovery typically require computing the t-SVD, which becomes computationally prohibitive as the data size grows.

To address this computational burden, factorization methods that represent the target tensor using smaller factors have attracted considerable attention. Zhou et al.\ \cite{zhou2017tensor} proposed an efficient low-tubal-rank factorization method for tensor completion. Their method uses the t-product to express a low-rank tensor as the product of two smaller tensors, thereby avoiding the computation of the t-SVD. This factorization has also been applied to robust tensor recovery \cite{zhou2019bayesian,he2023robust}. However, these methods require prior knowledge of the true tensor rank, which is often unavailable in practice. Several studies have therefore investigated tensor completion and robust tensor completion when the rank is unknown \cite{du2021unifying,jiang2023robust}. These studies concern tensor completion. For tensor sensing, we analyze the local recovery rate of factorized gradient descent when the tubal rank is overestimated.

Since the true tensor rank is often unknown in practice, one often has only a loose estimate of it. Establishing recovery guarantees and analyzing convergence rates for factorized overparameterized tensor recovery is therefore an important research direction. Related progress has been made in the matrix setting and for common gradient-descent-based algorithms. For noiseless overparameterized symmetric matrix sensing, Stöger and Soltanolkotabi \cite{stoger2021small} showed that gradient descent with sufficiently small random initialization achieves a recovery guarantee that depends on the initialization scale. Xiong et al.\ \cite{xiong2024overparam} further established an initialization-dependent geometric convergence rate for gradient descent with random initialization. Zhuo et al.\ \cite{zhuo2024complexity} studied the noisy overparameterized symmetric setting and showed that gradient descent converges sublinearly to the statistical error. For noisy overparameterized asymmetric matrix sensing, Chen et al.\ \cite{chen2026convergence} established local sublinear convergence for factorized gradient descent with a balancing regularizer. In addition, to mitigate the effect of ill-conditioning by modifying the optimization metric, several preconditioned gradient methods have been proposed for overparameterized matrix sensing, together with analyses of their convergence rates \cite{tong2021,zhang2021,xu2023,zhang2024noisy}.
Factorized overparameterized low-tubal-rank tensor recovery has also attracted growing attention. Liu et al.\ \cite{liu2024fgd} established sublinear convergence of factorized gradient descent for noisy tensor sensing in the T-PSD setting. Karnik et al.\ \cite{karnik2025implicit} showed that small random initialization induces an implicit preference for low tubal rank \cite{gunasekar2017implicit}. More recent analysis have quantified the recovery error of FGD for noisy tensor sensing in the T-PSD setting under small initialization \cite{liu2026small}, established a linear convergence rate for alternating preconditioned gradient descent under overparameterization \cite{liu2025apgd}, and combined asymmetric factors with gradient tracking in a decentralized estimation model \cite{song2026decentralized}. Nevertheless, the convergence rate of FGD for noisy overparameterized low-tubal-rank tensor sensing in the asymmetric setting remains to be characterized.

In addition to the tensor decomposition based on the t-product, overparameterization has also been investigated under several other tensor decomposition models. For CP decomposition, Wang et al.\ \cite{wang2020beyond} studied the approximation of a low-rank symmetric tensor using more rank-one components than its true rank and established guarantees for a variant of gradient descent. Arvanitakis et al.\ \cite{arvanitakis2025guarantees} subsequently showed that overparameterization enables global convergence of alternating least squares from random initialization for third-order tensor decomposition. In tensor completion, Hariz et al.\ \cite{hariz2022implicit} analyzed how overparameterized deep CP factorization can induce an implicit preference for solutions of low CP rank. For Tucker decomposition, Milanesi et al.\ \cite{milanesi2021implicit} observed empirically that gradient-based optimization of unconstrained deep Tucker factors tends to produce low-rank solutions. Hariz et al.\ \cite{hariz2024implicit} further characterized the structured sparse implicit regularization induced by deep Tucker factorization and its connection to low multilinear rank. In a distinct tensor-on-tensor regression setting, Luo and Zhang \cite{luo2024tensor} established convergence guarantees for Riemannian gradient descent and Riemannian Gauss-Newton methods when the Tucker rank is overestimated. Evidence for overparameterized tensor-train (TT) recovery is more limited. Milanesi et al.\ \cite{milanesi2021implicit} reported an empirical low-rank bias for unconstrained deep TT factorization. Qin et al.\ \cite{qin2024guaranteed} examined overestimated TT ranks in tensor sensing and completion experiments, but stated that their convergence theory applies when the rank is specified exactly. For tensor-ring (TR) decomposition, Chen et al.\ \cite{chen2020tensor} showed that spurious local minima may persist even when the bond dimension exceeds that of the target tensor; they also established one-loop convergence of alternating least squares under a larger bond dimension. 

Table~\ref{tab:gd-comparison} summarizes existing convergence-rate analysis of ordinary gradient descent across overparameterized matrix/tensor sensing model. And our work extends the result of low-tubal-rank tensor sensing to the asymmetric case.

The remainder of the paper is organized as follows. Section~\ref{sec:prelim} introduces the preliminaries and the overparametered low-tubal-rank tensor sensing model. Section~\ref{sec:theory} states the main convergence theory, while
Section~\ref{sec:complete-proofs} gives the complete proofs. The final section conclusions.

\begin{table}[t]
\centering
\small
\caption{Convergence of gradient descent for overparameterized matrix/tensor sensing. A dash denotes a single-factor model, for which a balancing penalty is unnecessary.}
\label{tab:gd-comparison}
\setlength{\tabcolsep}{4pt}
\renewcommand{\arraystretch}{1.15}
\begin{tabularx}{\textwidth}{@{}>{\raggedright\arraybackslash}p{2.8cm}>{\raggedright\arraybackslash}p{3.25cm}>{\raggedright\arraybackslash}p{2.85cm}>{\raggedright\arraybackslash}X@{}}
\toprule
Reference & Model & Balancing / noise & Rate \\
\midrule
Zhuo et al.\ \cite{zhuo2024complexity} & Symmetric matrix & --- / Yes & Local sublinear recovery\\
Xiong et al.\ \cite{xiong2024overparam} & Asymmetric matrix & No / No & Initialization-dependent geometric rate\\
Chen et al.\ \cite{chen2026convergence} & Asymmetric matrix & Yes / Yes & Local sublinear recovery\\
Liu et al.\ \cite{liu2024fgd} & T-PSD tensor & --- / Yes & Local sublinear recovery\\
This paper & Asymmetric tensor & Yes / Yes & Local sublinear recovery\\
\bottomrule
\end{tabularx}
\end{table}

\section{Problem formulation and preliminaries}
\label{sec:prelim}

\subsection{Basic notation}
\label{sec:basic-notation}
For a positive integer $m$, let $[m]:=\{1,\ldots,m\}$. Let $\mathbb N_0$ denote the set of all natural numbers. We use lowercase letters for scalars, uppercase letters for matrices, and calligraphic letters for third-order tensors.  For a third-order tensor $\cA\in\C^{d_1\times d_2\times d_3}$, write $A_{ij\ell}$ for its $(i,j,\ell)$ entry and $A^{(\ell)}:=\cA(:,:,\ell)$ for its $\ell$-th frontal slice. For real tensors of the same size, define
$\langle\cA,\cB\rangle:=\sum_{i,j,k}
 A_{ij\ell}B_{ij\ell}$, and $\|\cA\|_F:=\sqrt{\langle\cA,\cA\rangle}$.
For a matrix $A$, we write $\|A\|_2$ and $\|A\|_F$ for its spectral and Frobenius norms and $A^*$ for its conjugate transpose. And we denote $\sigma_{k}(A)$ as the $k$-largest singular eigenvalue of matrix $A$. The symbol $\Idop$ denotes the identity map on the real tensor space, $\Idop(\cH)=\cH$, whereas $\cI_d$ denotes the identity tensor. For nonnegative quantities, $a\lesssim b$ means $a\le Cb$ for a positive constant $C$.  We write $a\asymp b$ when $cb\le a\le Cb$ for positive constants $c,C$. For sequences, $O(\cdot)$ and $\Theta(\cdot)$ denote an upper bound and two-sided bounds, respectively. We use \(\Re c\) and \(\Im c\) to denote the real and imaginary parts of a complex number \(c\), respectively.

Let $F_{d_3}$ be the discrete Fourier transform matrix of order $d_3$, i.e., $(F_{d_3})_{jk}=e^{-2(j-1)(k-1)\pi i/d_3}$, so that $F_{d_3}^{-1}=d_3^{-1}F_{d_3}^*$.  The mode-three Fourier transform of
$\cA$ is denoted by $\widehat{\cA}=\fft(\cA,[],3)$, with frontal slices
$\widehat A^{(\ell)}$.  If $\cA$ is real, its Fourier slices satisfy $\widehat A^{(d_3-\ell+2)}=\overline{\widehat A^{(\ell)}}$, $\ell=2,\ldots,d_3$.  Parseval's identity gives
\begin{equation*}
 \langle\cA,\cB\rangle
 =\frac1{d_3}\sum_{\ell=1}^{d_3}
 \Re \operatorname{tr}
 \bigl(\widehat A^{(\ell)*}\widehat B^{(\ell)}\bigr),
 \quad
 \|\cA\|_F^2=\frac1{d_3}\sum_{\ell=1}^{d_3}
 \|\widehat A^{(\ell)}\|_F^2.
 \label{eq:parseval-main}
\end{equation*}
\paragraph{Sub-Gaussian measurements and noise.}
Following the Orlicz-norm convention
\cite[Sections~2.5 and 2.7]{vershynin2018high}, for a real random variable $\xi$ and
$p\in\{1,2\}$, define
\[
 \|\xi\|_{\psi_p}:=\inf\{u>0:\E\exp(|\xi|^p/u^p)\le2\}.
\]
A real random variable $\xi$ is called $K$-sub-Gaussian if $\|\xi\|_{\psi_2}\le K$ for some finite $K>0$. It is centered if $\E\xi=0$.
We call a real random tensor
$\cA\in\R^{d_1\times d_2\times d_3}$ \emph{centered, normalized, and $K$-sub-Gaussian} when its entries
$A_{pqh}$ are mutually independent and satisfy\begin{equation*}
\E A_{pqh}=0,\quad \E A_{pqh}^{2}=1,\quad
 \|A_{pqh}\|_{\psi_2}\le K
 \quad\text{for every }(p,q,h).
\label{K-sub-Gaussian}
\end{equation*}
Likewise, a noise variable $\varepsilon$ is called centered
$\sigma$-sub-Gaussian when
$\E\varepsilon=0$ and $\|\varepsilon\|_{\psi_2}\le\sigma$.
For complex $\xi$, we use
$\|\xi\|_{\psi_p}:=\max\{\|\Re\xi\|_{\psi_p},\|\Im\xi\|_{\psi_p}\}$.
The case $p=1$ similarly defines the sub-exponential norm used in the
concentration arguments. Gaussian and symmetric Rademacher variables are examples of sub-Gaussian random variables. We use the standard bound
\[
 \big\|\sum_{j=1}^{m}b_jX_j\big\|_{\psi_2}
 \le
 C_{\mathrm{sg}}
 \left(\max_{1\le j\le m}\|X_j\|_{\psi_2}\right)\|b\|_2,
\]
for every finite collection of independent centered real random variables
$X_1,\ldots,X_m$ and every $b\in\mathbb R^m$.  Here $C_{\mathrm{sg}}$ is an absolute constant.

\subsection{The t-product and tubal rank}

For $\cA\in\R^{d_1\times d_2\times d_3}$, define the block-circulant matrix and the fold and unfold operations \cite{kilmer2011factorization} by
\begin{align*}
 \bcirc(\cA)
 &:=%
 \begin{bmatrix}
  A^{(1)}&A^{(d_3)}&\cdots&A^{(2)}\\
  A^{(2)}&A^{(1)}&\cdots&A^{(3)}\\
  \vdots&\vdots&\ddots&\vdots\\
  A^{(d_3)}&A^{(d_3-1)}&\cdots&A^{(1)}
 \end{bmatrix},
 \label{eq:bcirc-definition}\\
 \unfold(\cA)&:=
\begin{bmatrix}A^{(1)\top}&\cdots&A^{(d_3)\top}\end{bmatrix}^{\top},
 \quad
 \fold(\unfold(\cA)):=\cA.
\end{align*} Let $\otimes$ be Kronecker product, the Fourier block-diagonalization identity gives
\begin{equation*}
 (F_{d_3}\otimes I_{d_1})\bcirc(\cA)
 (F_{d_3}^{-1}\otimes I_{d_2})
 =\bdiag\bigl(\widehat A^{(1)},\ldots,\widehat A^{(d_3)}\bigr).
\end{equation*}

\begin{definition}[t-product and t-transpose \cite{kilmer2011factorization}]
\label{def:tproduct}
For $\cA\in\R^{d_1\times q\times d_3}$ and
$\cB\in\R^{q\times d_2\times d_3}$, their t-product is
\begin{equation*}
 \cA\tprod\cB
 :=\fold\!\bigl(\bcirc(\cA)\unfold(\cB)\bigr)
 \in\R^{d_1\times d_2\times d_3}.
\end{equation*}
At each Fourier frequency, $\widehat{(\cA\tprod\cB)}^{(\ell)}
 =\widehat A^{(\ell)}\widehat B^{(\ell)}$. 
The t-transpose of $\cA$ is defined by
$\widehat{(\cA^{\ttran})}^{(\ell)}=\widehat A^{(\ell)*}$.
\end{definition}

\begin{definition}[Identity, orthogonality, and f-diagonality \cite{kilmer2011factorization} ]
\label{def:tensor-structural}
The identity tensor $\cI_d\in\R^{d\times d\times d_3}$ has first frontal
slice $I_d$ and all remaining frontal slices zero.  A square tensor
$\cQ\in\R^{d\times d\times d_3}$ is orthogonal if
$\cQ^{\ttran}\tprod\cQ
 =\cQ\tprod\cQ^{\ttran}=\cI_d$.
A tensor $\cP$ has t-orthonormal columns if
$\cP^{\ttran}\tprod\cP=\cI$.  A tensor is f-diagonal if every frontal
slice is diagonal.
\end{definition}

\begin{definition}[t-SVD, multirank, and tubal rank \cite{kilmer2011factorization,lu2018gaussian}]
\label{def:tsvd-rank}
Every $\cA\in\R^{d_1\times d_2\times d_3}$ admits a t-SVD
\begin{equation}
 \cA=\cU\tprod\cS\tprod\cV^{\ttran},
 \label{eq:tsvd-definition}
\end{equation}
where $\cU$ and $\cV$ are t-orthogonal and $\cS$ is f-diagonal.  Equivalently,
\eqref{eq:tsvd-definition} is the collection of matrix SVDs
$\widehat A^{(\ell)}=\widehat U^{(\ell)}
\widehat S^{(\ell)}\widehat V^{(\ell)*}$.
The multirank and tubal rank of $\cA$ are
\begin{equation*}
 \operatorname{rank}_{\rm multi}(\cA)
 :=\bigl(\rank(\widehat A^{(1)}),\ldots,
          \rank(\widehat A^{(d_3)})\bigr),\quad
\trank(\cA):=\max_{\ell\in[d_3]}\,\rank(\widehat A^{(\ell)}).
\end{equation*}
\end{definition}

\begin{definition}[t-spectral norm and tensor Loewner order \cite{lu2018gaussian,zheng2021t}]
\label{def:tensor-norm-order}
The t-spectral norm is
\begin{equation*}
 \snorm{\cA}
 :=\|\bcirc(\cA)\|_2
 =\max_{\ell\in[d_3]}\|\widehat A^{(\ell)}\|_2.
\end{equation*}
A t-symmetric tensor $\cH=\cH^{\ttran}$ is t-positive semidefinite, written
$\cH\succeq0$, if every $\widehat H^{(\ell)}$ is Hermitian positive semidefinite. For t-symmetric tensors, $\cH_1\preceq\cH_2$ means
$\cH_2-\cH_1\succeq0$. 
\end{definition}

\begin{definition}[Tensor condition number]
\label{ass:gap}
Let $\cX^\star\in\R^{d_1\times d_2\times d_3}$ be the target tensor. For every $\ell\in[d_3]$, define $r_\ell:=\rank(\widehat X^{\star(\ell)})$ and $r:=\max_{\ell\in[d_3]}r_\ell$. With
$\Omega_+:=\{\ell:r_\ell>0\}$, define
\begin{equation*}
 \underline\sigma
 :=\min_{\ell\in\Omega_+}\sigma_{r_\ell}
       (\widehat X^{\star(\ell)})>0,
 \quad
 \overline\sigma
 :=\max_{\ell\in[d_3]}\sigma_1(\widehat X^{\star(\ell)}),
 \quad \kappa:=\overline\sigma/\underline\sigma.
\end{equation*}
Then $\kappa$ is the condition number of $\cX^{\star}$.
\end{definition}
\subsection{Overparametered Low-tubal-rank Tensor Sensing Model}

Let $\cX^\star\in\R^{d_1\times d_2\times d_3}$ be an unknown nonzero third-order tensor with tubal rank $1\le r\le\min\{d_1,d_2\}$. We observe $n$ linear measurements generated by sensing tensors $\cA_i\in\R^{d_1\times d_2\times d_3}$:
\begin{equation}
  y_i=\langle \cA_i,\cX^\star\rangle+\varepsilon_i,
  \quad i=1,\ldots,n,
  \label{eq:model}
\end{equation}
The pairs $(\cA_i,\varepsilon_i)$ are independent across $i$, and $\cA_i$ and $\varepsilon_i$ are independent within each pair. Each $\cA_i$ is centered, normalized, and $K$-sub-Gaussian, and each $\varepsilon_i$ is centered and $\sigma$-sub-Gaussian in the sense of Section~\ref{sec:basic-notation}.

In this paper, we consider the following factorized overparametered low-tubal-rank tensor sensing model:
\begin{align}
\underset{\cL,\cR}{\min}~ \Phi_n(\cL,\cR):=\ \frac{1}{2n}\sum_{i=1}^n   \bigl(\langle\cA_i,\cL\tprod\cR^{\ttran}\rangle-y_i\bigr)^2+\frac18\bigl\|\cL^{\ttran}\tprod\cL- \cR^{\ttran}\tprod\cR\bigr\|_F^2,
  \label{eq:objective}
\end{align}
where $\cL\in\R^{d_1\times k\times d_3}$, $\cR\in\R^{d_2\times k\times d_3}$ and $k\ge r$.
Since any invertible and dimension-matched tensor $\cQ$, the factorizations $(\cL,\cR)$ and $(\cL\cQ,\cR\cQ^{-\ttran})$ represent the same tensor, we hence introduce the balance residual
\begin{equation*}
\cB(\cL,\cR):=\cL^{\ttran}\tprod\cL-\cR^{\ttran}\tprod\cR \in\R^{k\times k\times d_3}.
\end{equation*}
Note that any right t-orthogonal transformation preserves both the product and the balance residual of $(\cL,\cR)$. The minimum value of (\ref{eq:objective}) is the same as that of $$\underset{\cL,\cR}{\min}\ \frac{1}{2n}\sum_{i=1}^n \bigl(\langle\cA_i,\cL\tprod\cR^{\ttran}\rangle-y_i\bigr)^2.$$ This is because, given $(\cL,\cV)$, suppose that $\cU\tprod\cS\tprod\cV^{\ttran}$ is a t-SVD of $\cL\tprod\cV^{\ttran}$. Then, by setting  
$\tilde{\cL}=\cU\tprod\cS^{1/2}$, $\tilde{\cV}=\cV\tprod\cS^{1/2}$, we have \(\cB(\tilde{\cL},\tilde{\cV})=0\).
Moreover Lemma~\ref{lem:lifting} shows how the coefficient $1/8$ combines the two terms of the population objective into a single squared norm.

Write $\cB_t=\cB(\cL_t,\cR_t)$. Define $\cG_n(\cH):=\frac1n\sum_{i=1}^n \bigl(\langle\cA_i,\cH\rangle-y_i\bigr)\cA_i$. By direct computation, the factorized gradient descent with constant step size $\eta$ takes the explicit form
\begin{align}
 \cL_{t+1}
 &=\cL_t-\eta\left[
 \cG_n(\cL_t\tprod\cR_t^{\ttran})\tprod\cR_t
 +\frac12\cL_t\tprod\cB_t\right],
 \label{eq:L-update}\\
 \cR_{t+1}
 &=\cR_t-\eta\left[
\cG_n(\cL_t\tprod\cR_t^{\ttran})^{\ttran}\tprod\cL_t
 -\frac12\cR_t\tprod\cB_t\right].
 \label{eq:R-update}
\end{align} We study the local convergence rate analysis for the overparametered low-tubal-rank tensor sensing model (\ref{eq:objective}). 

\section{Main local convergence result of factorized gradient descent}
\label{sec:theory}
Given $\cH\in\mathbb{R}^{d_1\times d_2\times d_3}$, write 
\begin{equation}  \cM_n(\cH)=\frac1n\sum_{i=1}^n       \langle\cA_i,\cH\rangle\cA_i, \quad \cW_n       =\frac1n\sum_{i=1}^n\varepsilon_i\cA_i. \label{eq:normal-noise}\end{equation}
\begin{definition}[Spectral-to-spectral t-RIP; cf.\
\cite{stoger2021small,karnik2025implicit}]
\label{def:s2s}
For each integer $s\ge1$, define the spectral-to-spectral t-RIP constant of order $s$ of $\cM_n$ by
\begin{equation}
 \delta_s^{\mathrm{S}}:=\sup_{\substack{
  0\ne\cH\in\mathbb{R}^{d_1\times d_2\times d_3}\\\trank(\cH)\le s}}
 \frac{\snorm{(\cM_n-\Idop)(\cH)}}{\snorm{\cH}}.
 \label{eq:s2s}
\end{equation}
For $s\ge\min\{d_1,d_2\}$, the supremum is over all nonzero real tensors of the given dimensions.
\end{definition}

This definition extends the matrix condition in \cite{stoger2021small} and its t-symmetric tensor analogue in \cite{karnik2025implicit} to asymmetric tensors. And lemma~\ref{lem:app-rip-conversion} relates it to Frobenius t-RIP. Moreover, since $\trank(\cE_t)\le k+r\le2k$, Definition~\ref{def:s2s} gives the following bound at every iterate. \begin{equation} \snorm{\Delta_t} \le \delta^{\mathrm{S}}_{2k}\snorm{\cE_t}+\snorm{\cW_n}, \quad \Delta_t:=(\cM_n-\Idop)(\cE_t)-\cW_n. \label{eq:delta-bound} \end{equation}

Let $X^{\star}$ be the true tensor, for each frequency $\ell$, take a compact SVD $\widehat X^{\star(\ell)}=P_\ell\Sigma_\ell Q_\ell^*$ and set $U_{+,\ell}=2^{-1/2}[P_\ell^\top,Q_\ell^\top]^\top$ and $\Lambda_\ell=2\Sigma_\ell$. Define $\cM_+$ by $\widehat M_+^{(\ell)}=U_{+,\ell}\Lambda_\ell U_{+,\ell}^*$, with zero slice when $r_\ell=0$. Thus $\widehat M_+^{(\ell)}$ is the positive part of $2\widehat C^{\star(\ell)}$. Write
$\cZ_t=[\cL_t^{\ttran},\cR_t^{\ttran}]^{\ttran}$.  Define the product error
\begin{equation*}
 \cE_t:=\cL_t\tprod\cR_t^{\ttran}-\cX^\star.
\end{equation*}

In the following, we present the main conclusions of our paper, under the spectral-to-spectral t-RIP condition, the factorized gradient descent method for solving over-parameterized low-tubal-rank tensor sensing problem exhibits local sublinear convergence, and under certain rank conditions, it exhibits linear convergence. 

\begin{theorem}[Local convergence rate for FGD]
\label{thm:main}
Suppose $k\ge r$.  There are numerical
constants $c_0,c_1,c_2,c_{\rm rate},\hat{C},C_{\rm loc}>0$ such that, if
\begin{align}
 \snorm{\cZ_0\tprod\cZ_0^{\ttran}-\cM_+}&\le c_0\underline\sigma,
 \label{eq:init-basin}\\
 0<\eta\le c_1/\overline\sigma,\quad
 \delta^{\mathrm{S}}_{2k}\le c_2/\kappa,
 \quad & \kappa\snorm{\cW_n}\le c_2\underline\sigma, \label{eq:main-conditions}
\end{align}
then, for all $t\ge0$, the iterates of \eqref{eq:L-update}--\eqref{eq:R-update} satisfy
\begin{equation}
\snorm{\cZ_t\tprod\cZ_t^{\ttran}-\cM_+}
\le C_{\rm loc}\underline\sigma,
\label{eq:local-invariance}
\end{equation}
and
\begin{equation}
 \snorm{\cL_t\tprod\cR_t^{\ttran}-\cX^\star}
 \le \hat{C}\max\left\{
 \frac{1}{\eta t+1/\underline\sigma},
 \kappa\snorm{\cW_n}
 \right\}.
 \label{eq:main-rate}
\end{equation}
If $k=r$ and
\begin{equation}
 r_\ell=r\quad\text{for every }\ell\in[d_3]
 \label{eq:full-multirank}
\end{equation}
then the product error satisfies the sharper bound
\begin{equation}
\snorm{\cL_t\tprod\cR_t^{\ttran}-\cX^\star} \le \hat{C}\max\left\{ \underline\sigma(1-c_{\rm rate}\eta\underline\sigma)^t,\kappa\snorm{\cW_n}\right\}.
\label{eq:matched-rate}
\end{equation}
\end{theorem}
Subsection~\ref{sec:proof-main} proves this Theorem.

Below, we provide a bound on the statistical error $\snorm{\cW_n}$ caused by sub-Gaussian noise, and give the sample size required to satisfy the noise condition in Theorem \ref{thm:main}. The proof is in Subsection~\ref{sec:proof-random}. 

\begin{proposition}[Bound for sub-Gaussian noise]
\label{cor:subgaussian} Assume the sub-Gaussian sampling model in \eqref{eq:model}, with independence across and within the sample pairs. Fix $0<\zeta<1$. There are constants $\bar{C},C_N,C_K>0$ depending only on $K$ such that, if $n\ge \bar{C}(d_1+d_2+\log(d_3/\zeta))$, then with probability at least $1-\zeta$,
\begin{equation}
 \snorm{\cW_n} 
 \le
 C_N\sigma
 \sqrt{\frac{d_3(d_1+d_2+\log(\frac{d_3}{\zeta}))}{n}}.
 \label{eq:complete-noise-scale}
\end{equation}
On the same event, if in addition
\begin{align}
 n\ge C_K\frac{\kappa^2\sigma^2}{\underline\sigma^2}
d_3\bigl(d_1+d_2+\log(d_3/\zeta)\bigr),
 \label{eq:subgaussian-samples}
\end{align}
then the noise condition in \eqref{eq:main-conditions} holds, i.e., $\kappa\snorm{\cW_n} \le c_2\underline\sigma$.
\end{proposition}

The next proposition gives a sufficient condition for spectral initialization to satisfy \eqref{eq:init-basin}. Its proof appears in Subsection~\ref{subpro}.
\begin{proposition}[A sufficient condition for spectral initialization]
\label{prop:init}
Suppose $r\le k\le\min\{d_1,d_2\}$. Let $\cY_k=\cU_k\tprod\cS_k\tprod\cV_k^{\ttran}$ be a real rank-$k$ truncated t-SVD of $\cY=\frac{1}{n}\sum_i y_i\cA_i$. Initialize $\cL_0=\cU_k\tprod\cS_k^{1/2}$ and $\cR_0=\cV_k\tprod\cS_k^{1/2}$, where the square root is taken on the nonnegative diagonal Fourier slices of $\cS_k$.
Let $\cN=\cY-\cX^\star$. If
\begin{equation}
4\sqrt2 \max_{\ell\in[d_3]}\|\widehat N^{(\ell)}\|_F\le c_0\underline\sigma,
 \label{eq:init-sufficient}
\end{equation}
then the basin condition \eqref{eq:init-basin} holds, where $c_0$ is the
numerical constant in Theorem~\ref{thm:main}.
\end{proposition}

Below, we use an overparameterized example to show that for this example, within an arbitrarily small neighborhood of the true solution one can always find a point such that the sequence of iterates obtained by the factorized gradient descent algorithm starting from this point is $\Theta(1/(\eta t))$, which indicates that the sublinear convergence is tight.

\begin{remark}[Tight population trajectory]
Let $d_1=d_2=k=2$, $d_3=r=1$, and
$X^\star=\operatorname{diag}(\sigma_\star,0)$ with $\sigma_\star>0$.  Apply gradient descent with step size $\eta>0$ to the population objective in \eqref{population}, initialized at
$L_0=R_0=\operatorname{diag}(\sqrt{\sigma_\star},\frac{\alpha_0}{\sqrt{2}})$, $\alpha_0>0$. Define $e_t=\|L_tR_t^\top-X^\star\|_2$.  If $0<\eta e_0\le1/2$, then, for every $t\ge0$,
\begin{equation}
 \frac{1}{e_0^{-1}+6\eta t}
 \le e_t\le
 \frac{1}{e_0^{-1}+2\eta t}.
\label{eq:sharp-rate}
\end{equation}
Indeed, it holds $e_{t+1}=e_t(1-\eta e_t)^2$. Thus $0<\eta e_t\le1/2$ for all $t$. Writing $u=\eta e_t$, we obtain $e_{t+1}^{-1}-e_t^{-1}=\eta(2-u)/(1-u)^2$. The factor $(2-u)/(1-u)^2$ increases from $2$ to $6$ on $[0,1/2]$. Summing the reciprocal increments gives \eqref{eq:sharp-rate} and hence $e_t=\Theta(1/(\eta t))$. 
\end{remark}

\section{Proofs of the main results}
\label{sec:complete-proofs}
In this section, we prove the main results in Section \ref{sec:theory}. To this end, we divide the proof into two main parts. We first remove the sampling fluctuation and instead analyze the population objective function. We analyze the projections of the iterate sequence onto three spectral subspaces induced by the t-SVD of the true tensor. By analyzing their dynamics, the product error can be controlled block by block. Furthermore, we then introduce noise and analyze the empirical objective function as a perturbation of the population function. Similarly, we project the 
perturbation onto the three spectral subspaces and analyze the dynamics of their coordinates.

\subsection{The population lifting}
In this subsection, we introduce the population objective function, and by means of a balancing term we convert the two-variable formulation into a single-variable one.

By the properties of sensing tensor $\cA$ and noise $\cE$, we have 
\begin{equation}\E\bigl(\langle\cA,
\cL\tprod\cR^{\ttran}-\cX^\star\rangle-\cE\bigr)^2=\|\cL\tprod\cR^{\ttran}-\cX^\star\|_F^2+\E\cE^2,
\end{equation}
where the final term is independent of the factors. Define
\begin{equation}
 \cZ:=\begin{bmatrix}\cL\\\cR\end{bmatrix},
 \quad
 \cC^\star:=
 \begin{bmatrix}
   0&\cX^\star\\
   (\cX^\star)^{\ttran}&0
 \end{bmatrix}.
 \label{eq:lifting}
\end{equation}
Dropping this additive constant gives the population objective
\begin{align}
\Phi(\cL,\cR):=\E\Phi_n(\cL,\cR)= \frac12\|\cL\tprod\cR^{\ttran}-\cX^\star\|_F^2
 +\frac18\|\cL^{\ttran}\tprod\cL-\cR^{\ttran}\tprod\cR\|_F^2.
 \label{population}
\end{align}

\begin{lemma}
\label{lem:lifting}
For all conformable real tensors $\cL$ and $\cR$, we have 
\begin{align}
 \frac12\|\cL\tprod\cR^{\ttran}-\cX^\star\|_F^2
 +\frac18\|\cL^{\ttran}\tprod\cL-\cR^{\ttran}\tprod\cR\|_F^2 =\frac18\|\cZ\tprod\cZ^{\ttran}-2\cC^\star\|_F^2-\frac12\|\cX^\star\|_F^2.
 \label{eq:lifting-identity}
\end{align}
\end{lemma}

\begin{proof}
Apply the FFT along the third mode and fix a frequency $\ell$. Write $L=\widehat L^{(\ell)}$,
$R=\widehat R^{(\ell)}$, $X=\widehat X^{\star(\ell)}$, and
$Z=\left[\begin{smallmatrix}L\\R\end{smallmatrix}\right]$.  The lifted
residual has the Hermitian block form
\begin{equation*}
 ZZ^*-2\begin{bmatrix}0&X\\X^*&0\end{bmatrix}
 =\begin{bmatrix}
 LL^*&LR^*-2X\\
 RL^*-2X^*&RR^*
 \end{bmatrix}.
 \label{eq:lifting-block-expansion}
\end{equation*}
Consequently,
\begin{align}
 \frac18\left\|ZZ^*-2\begin{bmatrix}0&X\\X^*&0\end{bmatrix}\right\|_F^2
 -\frac12\|X\|_F^2
 &=\frac18\bigl(\|LL^*\|_F^2+\|RR^*\|_F^2
       +2\|LR^*\|_F^2\bigr)\notag\\
 &\quad-\operatorname{Re}\langle LR^*,X\rangle
       +\frac12\|X\|_F^2.
 \label{eq:lifting-expanded-rhs}
\end{align}
Expanding the the left-hand side of equation \cref{eq:lifting-identity} on the same slice gives
\begin{align}
 \frac12\|LR^*-X\|_F^2
 +\frac18\|L^*L-R^*R\|_F^2
 &=\frac12\|LR^*\|_F^2-\operatorname{Re}\langle LR^*,X\rangle
   +\frac12\|X\|_F^2\notag\\
 &\quad+\frac18\bigl(\|L^*L\|_F^2+\|R^*R\|_F^2
          -2\operatorname{Re}\langle L^*L,R^*R\rangle\bigr).
 \label{eq:lifting-expanded-lhs}
\end{align}
The identities
$\|L^*L\|_F=\|LL^*\|_F$,
$\|R^*R\|_F=\|RR^*\|_F$, and
$\langle L^*L,R^*R\rangle=\|LR^*\|_F^2$ show that
\eqref{eq:lifting-expanded-lhs} equals
\eqref{eq:lifting-expanded-rhs}.  Averaging the slice-wise equality with the
$1/d_3$ factor in Parseval's identity proves
\eqref{eq:lifting-identity}.  
\end{proof}

By Lemma \ref{lem:lifting}, we will study the lifted population objective function $\|\cZ\tprod\cZ^{\ttran}-2\cC^\star\|_F^2$.

\subsection{Three spectral subspaces and the projected population update}

In this subsection, we use t-SVD of the true tensor to construct three spectral subspaces. We project the gradient descent iterates of the lifted objective function onto these three spectral subspaces to obtain the iterative update formulas for the coordinates. In addition, based on the projected coordinates, we define six slice-wise Gram blocks, and we show that the product error can be controlled by the sizes of these six blocks.

Fix a frequency $\ell$. The compact SVD of the target slice gives
\begin{equation*}
 \widehat X^{\star(\ell)}
 =P_\ell\Sigma_\ell Q_\ell^*,
 \quad
U_{+,\ell}:=2^{-1/2}\begin{bmatrix}P_\ell\\Q_\ell\end{bmatrix},
 \quad
 U_{-,\ell}:=2^{-1/2}\begin{bmatrix}P_\ell\\-Q_\ell\end{bmatrix}, \quad
\Lambda_\ell:=2\Sigma_\ell.
\end{equation*}
Choose $W_\ell$ so that $[U_{+,\ell},U_{-,\ell},W_\ell]$ is unitary. The columns of $U_{+,\ell}$ and $U_{-,\ell}$ are eigenvectors of the lifted target slice $ \widehat C^{\star(\ell)}$ with eigenvalues given by the diagonal entries of $\Sigma_\ell$ and $-\Sigma_\ell$, respectively. And the columns of $W_\ell$ span its kernel. Therefore, we refer to these three subspaces as the positive, negative, and zero spectral  subspaces, respectively. Moreover, 
\begin{equation}
 2\widehat C^{\star(\ell)}
 =U_{+,\ell}\Lambda_\ell U_{+,\ell}^*
  -U_{-,\ell}\Lambda_\ell U_{-,\ell}^*
 =\widehat M_+^{(\ell)}-\widehat M_-^{(\ell)}.
 \label{eq:app-spectral-C}
\end{equation}
Here, $\widehat M_+^{(\ell)}=Z_+^{\star(\ell)}(Z_+^{\star(\ell)})^*$ and $\widehat M_-^{(\ell)}=Z_-^{\star(\ell)}(Z_-^{\star(\ell)})^*$,
where $\widehat Z_+^{\star(\ell)}=\begin{bmatrix}P_\ell\Sigma_\ell^{1/2}\\Q_\ell\Sigma_\ell^{1/2}
\end{bmatrix}$ and $\widehat Z_-^{\star(\ell)}=\begin{bmatrix}P_\ell\Sigma_\ell^{1/2}\\-Q_\ell\Sigma_\ell^{1/2}
\end{bmatrix}$.
Projecting the iterates onto the above three spectral subspaces $\{U_{+,\ell},U_{-,\ell},W_\ell\}$, we obtain the unique expansion
\begin{equation*}
 \widehat Z_t^{(\ell)}
=U_{+,\ell}S_{t,\ell}+U_{-,\ell}N_{t,\ell}+W_\ell T_{t,\ell},
 \label{eq:app-decomposition}
\end{equation*}
where
\begin{equation*}
 S_{t,\ell}=U_{+,\ell}^* \widehat Z_t^{(\ell)},\quad N_{t,\ell}=U_{-,\ell}^* \widehat Z_t^{(\ell)}\in\C^{r_\ell\times k},\quad
 T_{t,\ell}=W_{\ell}^* \widehat Z_t^{(\ell)}\in\C^{(d_1+d_2-2r_\ell)\times k},
\label{eq:app-indexed-coefficients}
\end{equation*}
and
\begin{equation}
 H_{t,\ell}:=\widehat Z_t^{(\ell)*}\widehat Z_t^{(\ell)}
 =S_{t,\ell}^*S_{t,\ell}
  +N_{t,\ell}^*N_{t,\ell}
  +T_{t,\ell}^*T_{t,\ell}\in\C^{k\times k}.
 \label{eq:app-indexed-H}
\end{equation}
 
Let the superscript $+$ denotes the result of one population gradient decent step from the current iterate. And we reserve the subscript $t+1$ for the empirical iterate in the following Subsection \ref{sec4-4}. Differentiating the lifted objective in Lemma~\ref{lem:lifting} gives the population update
\begin{equation}
 \cZ_t^+=\cZ_t-\frac\eta2 (\cZ_t\tprod\cZ_t^{\ttran}-2\cC^\star)\tprod\cZ_t.
 \label{eq:app-pop-update}
\end{equation}
Projection onto the three spectral subspaces gives, at each frequency $\ell$, the recursions
\begin{align}
 S_{t,\ell}^+&=S_{t,\ell}-\frac\eta2
   (S_{t,\ell}H_{t,\ell}-\Lambda_\ell S_{t,\ell}),
 \label{eq:app-Srec}\\
 N_{t,\ell}^+&=N_{t,\ell}-\frac\eta2
   (N_{t,\ell}H_{t,\ell}+\Lambda_\ell N_{t,\ell}),
 \label{eq:app-Nrec}\\
 T_{t,\ell}^+&=T_{t,\ell}-\frac\eta2T_{t,\ell}H_{t,\ell}.
 \label{eq:app-Trec}
\end{align}
Define the six slice-wise Gram blocks 
\begin{align}
 A_{t,\ell}&=S_{t,\ell}S_{t,\ell}^*-\Lambda_\ell,&
 B_{t,\ell}&=S_{t,\ell}N_{t,\ell}^*,&
 C_{t,\ell}&=S_{t,\ell}T_{t,\ell}^*,\notag\\
 E_{t,\ell}&=N_{t,\ell}N_{t,\ell}^*,&
 F_{t,\ell}&=N_{t,\ell}T_{t,\ell}^*,&
 G_{t,\ell}&=T_{t,\ell}T_{t,\ell}^*,
 \label{eq:app-sixblocks}
\end{align}
and
\begin{equation}
 x_t:=\max_{\ell}\max_{J\in\{A,B,C,E,F\}}\|J_{t,\ell}\|_2,
 \quad g_t:=\max_\ell\|G_{t,\ell}\|_2,
 \quad \rho_t:=\max\{x_t,g_t\}.
 \label{eq:app-rho}
\end{equation}
The quantities $x_t^+$ and $g_t^+$ denote the same frequencywise maxima formed from the six blocks after one population gradient decent step. Moreover, in the unitary basis $Q_\ell=[U_{+,\ell},U_{-,\ell},W_\ell]$ at frequency $\ell$, the lifted Gram error $\cZ_t\tprod\cZ_t^{\ttran}-\cM_+$ has the block form
\begin{equation}
Q_\ell^*( \widehat Z_t^{(\ell)}\widehat Z_t^{(\ell)*}-\widehat M_+^{(\ell)}) Q_\ell=
 \begin{bmatrix}
 A_{t,\ell}&B_{t,\ell}&C_{t,\ell}\\
 B_{t,\ell}^*&E_{t,\ell}&F_{t,\ell}\\
 C_{t,\ell}^*&F_{t,\ell}^*&G_{t,\ell}
 \end{bmatrix}.
 \label{eq:app-blockmatrix}
\end{equation}
Each block is a compression of the lifted Gram error, and the product error $\cE_t$ is the off-diagonal block of $\cZ_t\tprod\cZ_t^{\ttran}-\cM_+$. Thus, by (\ref{eq:app-rho}) and (\ref{eq:app-blockmatrix}),
\begin{equation}
 \rho_t\le
 \snorm{\cZ_t\tprod\cZ_t^{\ttran}-\cM_+}\le3\rho_t,
 \quad
 \snorm{\cE_t}\le3\rho_t.
 \label{eq:app-product-bound}
\end{equation}

\subsection{Block contraction of population update}

In this subsection, we present the dynamics analysis for the population update of the six blocks introduced in the previous subsection. We show that the five blocks associated with the positive and negative spectral subspaces possess linear restoring terms, while the block governed by the null spectral subspace contracts only through a quadratic self-interaction.

\begin{lemma}[Contraction of population update]
\label{lem:app-population}
There are constants $c_{\rm loc},c_{\rm step},c_{\rm pop},C_{\rm pop}>0$
such that, if $\rho_t\le c_{\rm loc}\underline\sigma$ and
$0<\eta\le c_{\rm step}/\overline\sigma$, then
\begin{align}
 x_t^+
 &\le(1-c_{\rm pop}\eta\underline\sigma)x_t
       +C_{\rm pop}\eta\rho_t^2,
 \label{eq:app-pop-nz}\\
 g_t^+
 &\le g_t-c_{\rm pop}\eta g_t^2.
 \label{eq:app-pop-g}
\end{align}
\end{lemma}

\begin{proof}
We first work on one Fourier slice and then take the maximum over frequencies $\ell$. Fix $(t,\ell)\in\mathbb N_0\times[d_3]$
and write
\begin{equation*}
 S:=S_{t,\ell},\quad N:=N_{t,\ell},\quad T:=T_{t,\ell},
 \quad H:=H_{t,\ell},\quad
 \Lambda:=\Lambda_\ell.
 \label{eq:app-fixed-t-ell}
\end{equation*}
Assume first that $r_\ell>0$. 
We have $2\underline\sigma I_{r_\ell}\preceq\Lambda \preceq2\overline\sigma I_{r_\ell}$. Suppressing $(t,\ell)$ in the block notation, set
\[
 Y=\begin{bmatrix}S\\N\\T\end{bmatrix},\quad
 \mathbb G=YY^*=\begin{bmatrix}K_S&B&C\\B^*&E&F\\C^*&F^*&G\end{bmatrix},
 \quad K_S=\Lambda+A,
\]
\[
 \mathbb L=\diag(\Lambda,-\Lambda,0),\qquad
 \mathbb R=\mathbb G-\mathbb L
=\begin{bmatrix}A&B&C\\B^*&E+\Lambda&F\\C^*&F^*&G\end{bmatrix}.
\]
Choose $c_{\rm step}$ so that 
\begin{equation}
0\preceq I-\eta\Lambda\preceq I,\quad c_{\rm step}(2+3c_{\rm loc})\le1,\quad 3\eta c_{\rm loc}\underline\sigma\le 2.
\label{step}
\end{equation}
Stacking \eqref{eq:app-Srec}--\eqref{eq:app-Trec} gives
$Y^+=(I-\eta\mathbb R/2)Y$.  Consequently,
\begin{equation*}
 \mathbb G^+=\mathbb G-\frac\eta2(\mathbb R\mathbb G+
 \mathbb G\mathbb R)+\frac{\eta^2}{4}\mathbb R\mathbb G\mathbb R.
 \label{eq:app-gram-identity}
\end{equation*}
Direct block multiplication of the first-order term gives
\begin{align}
 A^+&=A-\tfrac\eta2(AK_S+K_SA)-\eta(BB^*+CC^*)+R_A,\notag\\
 B^+&=B-\tfrac\eta2(\Lambda B+B\Lambda)
       -\eta(AB+BE+CF^*)+R_B,\notag\\
 C^+&=C-\tfrac\eta2\Lambda C-\eta(AC+BF+CG)+R_C,\notag\\
 E^+&=P_\Lambda EP_\Lambda-\eta(B^*B+E^2+FF^*)+R_E,\notag\\
 F^+&=F-\tfrac\eta2\Lambda F-\eta(B^*C+EF+FG)+R_F,
 \label{eq:app-five-rec}
\end{align}
where $P_\Lambda=I-\eta\Lambda/2$,
$R_J=(\eta^2/4)[\mathbb R\mathbb G\mathbb R]_J$ for $J=A,B,C,F$, and $R_E=\frac{\eta^2}{4}
\bigl([\mathbb R\mathbb G\mathbb R]_{22}-\Lambda E\Lambda\bigr)$.
Set $\widetilde R_J:=4R_J/\eta^2$.  Substituting $K_S=\Lambda+A$ and expanding every product gives
\begin{align*}
 \widetilde R_A
 &=A\Lambda A
   +\begin{gathered}
      A^3+ABB^*+ACC^*+BB^*A+BEB^*\\
      {}+BFC^*+CC^*A+CF^*B^*+CGC^*
    \end{gathered},
\\
 \widetilde R_B
 &=A\Lambda B+AB\Lambda+BE\Lambda+CF^*\Lambda
 +\begin{gathered}
      A^2B+ABE+ACF^*+BB^*B+BE^2\\
      {}+BFF^*+CC^*B+CF^*E+CGF^*
    \end{gathered},
 \end{align*}
 \begin{align*}
 \widetilde R_C
 &=A\Lambda C
   +\begin{gathered}
      A^2C+ABF+ACG+BB^*C+BEF\\
      {}+BFG+CC^*C+CF^*F+CG^2
    \end{gathered},
\\
 \widetilde R_E
 &=[\mathbb R\mathbb G\mathbb R]_{22}-\Lambda E\Lambda\notag\\
 &=\begin{gathered}
      B^*\Lambda B+B^*B\Lambda+\Lambda B^*B+E^2\Lambda\\
      {}+\Lambda E^2+\Lambda FF^*+FF^*\Lambda
    \end{gathered}
    +\begin{gathered}
      B^*AB+B^*BE+B^*CF^*+EB^*B+E^3\\
      {}+EFF^*+FC^*B+FF^*E+FGF^*
    \end{gathered},
 \label{eq:app-rem-E-expansion}\\
 \widetilde R_F
 &=B^*\Lambda C+\Lambda B^*C+\Lambda EF+\Lambda FG+\begin{gathered}
      B^*AC+B^*BF+B^*CG+EB^*C+E^2F\\
      {}+EFG+FC^*C+FF^*F+FG^2
    \end{gathered}.
\end{align*}
The expansion terms of each expression can be divided into two sets: one is the product of $\Lambda$ and two error blocks, which belong to $\{A,B,C,E,F,G\}$, and the other is the product of three error blocks.
Since $\|\Lambda\|_2\le2\overline\sigma$ and every error block has norm at most
$\rho:=\rho_t$, submultiplicativity now gives the term-by-term bounds
\begin{align*}
 \|R_A\|_2
 &\le\frac{\eta^2}{4}
\bigl(2\overline\sigma\rho^2+9\rho^3\bigr),&
 \|R_B\|_2
 &\le\frac{\eta^2}{4}
\bigl(8\overline\sigma\rho^2+9\rho^3\bigr),\notag\\
 \|R_C\|_2
 &\le\frac{\eta^2}{4}
  \bigl(2\overline\sigma\rho^2+9\rho^3\bigr),&
 \|R_E\|_2
 &\le\frac{\eta^2}{4} \bigl(14\overline\sigma\rho^2+9\rho^3\bigr),\notag\\
 \|R_F\|_2
 &\le\frac{\eta^2}{4}    \bigl(8\overline\sigma\rho^2+9\rho^3\bigr).
\end{align*}
Consequently,
\begin{equation}
 \max_{J\in\{A,B,C,E,F\}}\|R_J\|_2
 \le\frac{\eta^2}{4}
    \bigl(14\overline\sigma\rho^2+9\rho^3\bigr)
 \le\frac{14+9c_{\rm loc}}{4}\eta^2
       \overline\sigma\rho^2
 \le\frac{(14+9c_{\rm loc})c_{\rm step}}{4}\eta\rho^2.
 \label{eq:app-rem-bound}
\end{equation}

By \eqref{step} and $\Lambda\succeq 2\underline\sigma I$, we have
\[
 \|I-\eta\Lambda\|_2\le 1-2\eta\underline\sigma,
 \quad
 \|P_\Lambda\|_2
 =\|I-\eta\Lambda/2\|_2\le 1-\eta\underline\sigma.
\]
The linear terms in \eqref{eq:app-five-rec} therefore satisfy
\begin{align}
 \left\|X-\frac{\eta}{2}(\Lambda X+X\Lambda)\right\|_2
 &\le (1-2\eta\underline\sigma)\|X\|_2,
 && X\in\{A,B\}, \notag\\
 \left\|X-\frac{\eta}{2}\Lambda X\right\|_2
 &\le (1-\eta\underline\sigma)\|X\|_2,
 && X\in\{C,F\}, \notag\\
 \|P_\Lambda E P_\Lambda\|_2
 &\le (1-\eta\underline\sigma)^2\|E\|_2.
 \label{eq:app-linear-contractions}
\end{align}
For the first bound, write
\[
 X-\frac{\eta}{2}(\Lambda X+X\Lambda)
 =\frac12\bigl((I-\eta\Lambda)X+X(I-\eta\Lambda)\bigr)
\]
and apply the triangle inequality and submultiplicativity.
For the second bound, use
$X-\frac{\eta}{2}\Lambda X=P_\Lambda X$.
The third bound follows from
$\|P_\Lambda E P_\Lambda\|_2\le\|P_\Lambda\|_2^2\|E\|_2$. 

With
$q:=\max\{\|A\|_2,\|B\|_2,\|C\|_2,\|E\|_2,\|F\|_2\}\le\rho$, \eqref{eq:app-linear-contractions} and submultiplicativity give
\begin{align}
 \|A^+\|_2
 &\le(1-2\eta\underline\sigma)\|A\|_2
      +\eta\|A\|_2^2+\eta\|B\|_2^2+\eta\|C\|_2^2
      +\|R_A\|_2,\notag\\
 \|B^+\|_2
 &\le(1-2\eta\underline\sigma)\|B\|_2
      +\eta(\|A\|_2\|B\|_2+\|B\|_2\|E\|_2
             +\|C\|_2\|F\|_2)+\|R_B\|_2,\notag\\
 \|C^+\|_2
 &\le(1-\eta\underline\sigma)\|C\|_2
      +\eta(\|A\|_2\|C\|_2+\|B\|_2\|F\|_2
             +\|C\|_2\|G\|_2)+\|R_C\|_2,\notag\\
 \|E^+\|_2
 &\le(1-\eta\underline\sigma)^2\|E\|_2
      +\eta(\|B\|_2^2+\|E\|_2^2+\|F\|_2^2)+\|R_E\|_2,\notag\\
 \|F^+\|_2
 &\le(1-\eta\underline\sigma)\|F\|_2
      +\eta(\|B\|_2\|C\|_2+\|E\|_2\|F\|_2
             +\|F\|_2\|G\|_2)+\|R_F\|_2.
 \label{eq:app-five-norm-bounds}
\end{align}
By \eqref{eq:app-rem-bound} and
$(1-\eta\underline\sigma)^2\le1-\eta\underline\sigma$, taking the maximum in \eqref{eq:app-five-norm-bounds} yields
\[
 \max_{J\in\{A,B,C,E,F\}}\|J^+\|_2
 \le(1-\eta\underline\sigma)q+C_{\rm pop}\eta\rho^2,
\]
where $C_{\rm pop}=3+\frac{(14+9c_{\rm loc})c_{\rm step}}{4}$.
This proves the slice-wise version of \eqref{eq:app-pop-nz} for any $c_{\rm pop}\le 1$. 
For the null block, \eqref{eq:app-Trec} gives
\[
 G^+=T(I-\eta H/2)^2T^*
 =G-\eta THT^*+\frac{\eta^2}{4}TH^2T^*.
\]
Indeed,
$\|H\|_2=\|YY^*\|_2\le2\overline\sigma+3\rho_t
\le(2+3c_{\rm loc})\overline\sigma$.
Since we choose $c_{\rm step}(2+3c_{\rm loc})\le1$, then $0\preceq\eta H\preceq I$, so
$H^2\preceq\eta^{-1}H$.  Also $THT^*\succeq TT^*TT^*=G^2$.
Therefore
\[
 0\preceq G^+\preceq G-\frac{3\eta}{4}G^2.
\]
The scalar map $q\mapsto q-(3\eta/4)q^2$ is increasing on
$[0,c_{\rm loc}\underline\sigma]$ by \eqref{step}. For $g_\ell=\|G^{(\ell)}\|_2\le g_t$, this gives $\|G^{+(\ell)}\|_2\le g_\ell-(3\eta/4)g_\ell^2 \le g_t-(3\eta/4)g_t^2$.

If $r_\ell=0$, the first five blocks are absent and their norms are zero; the same null-block argument applies with $Y=T$. Taking the maxima over $\ell$ proves \eqref{eq:app-pop-nz}--\eqref{eq:app-pop-g}.
\end{proof}

\subsection{Block contraction for empirical perturbation and noise}\label{sec4-4}

In this subsection, we take the sampling fluctuation and noise into account, and similarly project them onto the three spectral subspaces for dynamics analysis.

Define $\widetilde\Delta_t= \begin{bmatrix}0&\Delta_t\\\Delta_t^{\ttran}&0\end{bmatrix}$.
Subtracting the population update from the empirical update gives
\begin{equation}
 \cZ_{t+1}=\cZ_t^+-\eta\widetilde\Delta_t\tprod\cZ_t,
 \label{eq:app-empirical-update}
\end{equation}
where $\snorm{\widetilde\Delta_t}=\snorm{\Delta_t}$. Fix a frequency $\ell$ and write $U_{0,\ell}:=W_\ell$. For $a,b\in\{+,-,0\}$ define
\begin{equation*}
 \Delta_{ab,t,\ell}:=U_{a,\ell}^*
\widehat{\widetilde\Delta}_t^{(\ell)}U_{b,\ell}.
\end{equation*}
Every such compression has norm at most
$\delta_t:=\snorm{\Delta_t}$.  Put
\begin{align}
 P_{S,t,\ell}&=\Delta_{++,t,\ell}S_{t,\ell}+
 \Delta_{+-,t,\ell}N_{t,\ell}+\Delta_{+0,t,\ell}T_{t,\ell},\notag\\
 P_{N,t,\ell}&=\Delta_{-+,t,\ell}S_{t,\ell}+
 \Delta_{--,t,\ell}N_{t,\ell}+\Delta_{-0,t,\ell}T_{t,\ell},\notag\\
 P_{T,t,\ell}&=\Delta_{0+,t,\ell}S_{t,\ell}+
 \Delta_{0-,t,\ell}N_{t,\ell}+\Delta_{00,t,\ell}T_{t,\ell}.
 \label{eq:app-Pblocks}
\end{align}
Projection of \eqref{eq:app-empirical-update} yields
\begin{equation}
 S_{t+1,\ell}=S_{t,\ell}^+-\eta P_{S,t,\ell},\quad
 N_{t+1,\ell}=N_{t,\ell}^+-\eta P_{N,t,\ell},\quad
 T_{t+1,\ell}=T_{t,\ell}^+-\eta P_{T,t,\ell}.
 \label{eq:app-perturbed-coeff}
\end{equation}
For each Gram block in \eqref{eq:app-sixblocks}, let $J_{XY,t,\ell}$ denote the product of its two coefficient matrices $X_{t,\ell}Y_{t,\ell}^*$, with $\Lambda_\ell$ subtracted for the $(S,S)$ block. Here, $X,Y\in \{S,N,T\}$, and for example $J_{SS,t,\ell}=A_{t,\ell}$. Define $J^+_{XY,t,\ell}$ analogously after one population update step. Expanding \eqref{eq:app-perturbed-coeff} gives
\begin{equation}
 J_{XY,t+1,\ell}-J_{XY,t,\ell}^+
 =-\eta(X_{t,\ell}^+P_{Y,t,\ell}^*
          +P_{X,t,\ell}Y_{t,\ell}^{+*})
   +\eta^2P_{X,t,\ell}P_{Y,t,\ell}^*.
 \label{eq:app-six-empirical-corrections}
\end{equation}



Whenever $\rho_t\le c_{\rm loc}\underline\sigma$,
\eqref{eq:app-indexed-H} and \eqref{eq:app-product-bound} imply
\begin{equation*}
 \snorm{\cZ_t}\le C_0\sqrt{\overline\sigma}, \quad C_0=\sqrt{3c_{\rm loc}+2}.
 \label{eq:app-coeff-bounds}
\end{equation*}
Indeed,
\[
 \snorm{\cZ_t}^2
 =\snorm{\cZ_t\tprod\cZ_t^{\ttran}}
 \le\snorm{\cM_+}+3\rho_t
 \le2\overline\sigma+3c_{\rm loc}\underline\sigma.
\]
Moreover, by \eqref{eq:app-spectral-C},
$\snorm{\cM_-}:=\max_\ell\|\widehat M_-^{(\ell)}\|_2
\le2\overline\sigma$, and hence
\begin{equation*}
 \snorm{\cZ_t\tprod\cZ_t^{\ttran}-2\cC^\star}
 \le\snorm{\cZ_t\tprod\cZ_t^{\ttran}-\cM_+}
      +\snorm{\cM_-}
 \le3\rho_t+2\overline\sigma.
\end{equation*}
Consequently, \eqref{eq:app-pop-update} yields
\begin{align*}
 \snorm{\cZ_t^+} &\le\left[1+\frac\eta2(3\rho_t+2\overline\sigma)\right]\snorm{\cZ_t}\le C_0(1+(1+1.5c_{\rm loc})\eta\overline\sigma)\sqrt{\overline\sigma}\\&\le C_0(1+(1+1.5c_{\rm loc})c_{\rm step})\sqrt{\overline\sigma}.
\end{align*}
Let $C_1=C_0(1+(1+1.5c_{\rm loc})c_{\rm step})$. Whenever $\eta\le c_{\rm step}/\overline\sigma$, we have \[\max_{\ell}\{\|S_{t,\ell}^+\|_2,
                    \|N_{t,\ell}^+\|_2,
                    \|T_{t,\ell}^+\|_2\}
 \le C_1\sqrt{\overline\sigma}.\]
Moreover, equations \eqref{eq:app-Pblocks} give
\begin{equation*}
 \max_{\ell}\{\|P_{S,t,\ell}\|_2,\|P_{N,t,\ell}\|_2,\|P_{T,t,\ell}\|_2\}\le C_1\delta_t\sqrt{\overline\sigma}.
\end{equation*}
It follows from \eqref{eq:app-six-empirical-corrections} that the perturbation $J_{XY,t+1,\ell}-J_{XY,t,\ell}^+$ of each of the five blocks involving $S$ or $N$ has norm at most
\begin{equation}
 C_2\eta\overline\sigma\delta_t
 +C_2\eta^2\overline\sigma\delta_t^2, ~~C_2=2C_1^2.
 \label{eq:app-crude-emp}
\end{equation}
For the null block, we retain the factor $\rho_t$ in the first-order perturbation bound. At a fixed frequency,
$T_{t,\ell}^+=T_{t,\ell}(I-\eta H_{t,\ell}/2)$ and by definition we have
\begin{align*}
 T_{t,\ell}^+S_{t,\ell}^*&=C_{t,\ell}^*-\frac\eta2[(\Lambda_{\ell}+A_{t,\ell})C_{t,\ell}+B_{t,\ell}F_{t,\ell}+C_{t,\ell}G_{t,\ell}]^*,\\
 T_{t,\ell}^+N_{t,\ell}^*&=F_{t,\ell}^*-\frac\eta2[B_{t,\ell}^*C_{t,\ell}+E_{t,\ell}F_{t,\ell}+F_{t,\ell}G_{t,\ell}]^*,\\
 T_{t,\ell}^+T_{t,\ell}^*&=G_{t,\ell}-\frac\eta2[C_{t,\ell}^*C_{t,\ell}+F_{t,\ell}^*F_{t,\ell}+G_{t,\ell}^2].
\end{align*}
Thus each left-hand side is at most $(1+\frac{\eta}{2}(3\rho_t+2\overline{\sigma}))\rho_t\le (1+(1+1.5c_{\rm loc})c_{\rm step})\rho_t$ in operator norm, uniformly
over $\ell$, and
\begin{equation}
 \max_\ell\bigl(\|T_{t,\ell}^+P_{T,t,\ell}^*\|_2
 +\|P_{T,t,\ell}T_{t,\ell}^{+*}\|_2\bigr)
 \le 6(1+(1+1.5c_{\rm loc})c_{\rm step})\delta_t\rho_t.
 \label{eq:app-sharp-null}
\end{equation}

Combining Lemma~\ref{lem:app-population} with \eqref{eq:app-crude-emp}--\eqref{eq:app-sharp-null}, we obtain the following recursions for some numerical constants $\mu>0$ and $\overline C\ge1$.
\begin{align}
 x_{t+1}
 &\le(1-\mu\eta\underline\sigma)x_t+\overline{C}\eta\rho_t^2+\overline{C}\eta\overline\sigma\delta_t
 +\overline{C}\eta^2\overline\sigma\delta_t^2,
 \label{eq:app-master-x}\\
 g_{t+1}
 &\le g_t-\mu\eta g_t^2+\overline{C}\eta\delta_t\rho_t
 +\overline{C}\eta^2\overline\sigma\delta_t^2.
 \label{eq:app-master-g}
\end{align}

The following lemma provides iterative inequalities for the upper bound of the six Gram blocks in the empirical update, showing that these blocks contract through a quadratic self-interaction and keep decreasing until they fall below a certain threshold, after which the iterates are guaranteed to remain below this threshold.

\begin{lemma}
\label{lem:app-master}
There are constants $K,C_\star,c_\star>0$ such that if
\begin{equation}
 \rho_t\le c_{\rm loc}\underline\sigma,\quad
 \eta\overline\sigma\le c_\star,\quad
 a\le c_\star/\kappa,\quad
 \kappa b\le c_\star\underline\sigma,\quad
 \delta_t\le a\rho_t+b,
 \label{eq:app-master-assumptions}
\end{equation}
and $\epsilon=C_\star\kappa b$, then
\begin{align}
 \rho_t\ge2K\epsilon&\Longrightarrow
 \rho_{t+1}\le\rho_t-c_\star\eta\rho_t^2,
 \label{eq:app-outside}\\
 \rho_t\le2K\epsilon&\Longrightarrow
 \rho_{t+1}\le2K\epsilon.
 \label{eq:app-inside}
\end{align}
\end{lemma}

\begin{proof}
Enlarge $\overline{C}\ge1$ so that
\eqref{eq:app-master-x}--\eqref{eq:app-master-g} hold. First choose
$c_{\rm loc}$ and the step constant so that
\begin{equation*}
 c_{\rm loc}\le1,\quad \overline{C}c_{\rm loc}\le\mu/64,\quad
 \overline{C}\eta\overline\sigma\le\mu/64,\quad
 \mu\eta c_{\rm loc}\underline\sigma\le1/4.
 \label{eq:app-small-constants}
\end{equation*}
Choose $K\ge1$, then $\theta>0$ sufficiently small that
\begin{equation*}
 \overline{C}(c_{\rm loc}+\theta+c_{\rm loc}\theta^2)\le\mu/4,\quad
 \overline{C}(\theta+\theta^2)\le\mu/8,\quad \theta\le1.
 \label{eq:app-theta}
\end{equation*}
Finally, choose $C_\star$ large and $c_\star$ small so that
\begin{equation} \overline{C}\left(c_\star+\frac1{2KC_\star}\right)\le\theta,
 \quad 2KC_\star c_\star\le c_{\rm loc},\quad
 c_\star\le\min\{\mu/8,c_{\rm step},1\},\quad
 \mu c_\star\le1/4.
 \label{eq:app-hierarchy}
\end{equation}
Outside the $2K\epsilon$ ball, $\rho_t\ge2K\epsilon=2KC_\star\kappa b$, hence $b\le\rho_t/(2KC_\star\kappa)$. Substituting this bound and $a\le c_\star/\kappa$ into the perturbation estimate yields
\begin{equation*}
\delta_t\le\theta\rho_t/\kappa.
\end{equation*}

If $\rho_t=0$ and $b=0$, then $\delta_t=0$ and both recursions give
$\rho_{t+1}=0$.  For the remaining outside case, set $d=\rho_t>0$ and
suppose $d\ge2K\epsilon$.  Since
$\overline\sigma/\kappa=\underline\sigma$, $d\le
c_{\rm loc}\underline\sigma$, and $\eta\overline\sigma\le1$, the total
positive forcing in \eqref{eq:app-master-x} obeys
\begin{align}
 Q_x :=\overline{C}\eta d^2+\overline{C}\eta\overline\sigma\delta_t   +\overline{C}\eta^2\overline\sigma\delta_t^2\le \overline{C}\eta\underline\sigma d
 \left(c_{\rm loc}+\theta+c_{\rm loc}\theta^2\right)
 \le\frac\mu4\eta\underline\sigma d.
 \label{eq:app-Qx-outside}
\end{align}
If $x_t\ge d/2$, then
\begin{align}
 x_{t+1}
 &\le d-\mu\eta\underline\sigma(d/2)+Q_x
 \le d-\frac\mu4\eta\underline\sigma d
 \le d-c_\star\eta d^2,
  \label{eq:app-Qx-outside1}
\end{align}
where the last inequality uses $d\le\underline\sigma$.  If $x_t<d/2$, then
\begin{equation}
 x_{t+1}\le d/2+Q_x\le3d/4
 \le d-c_\star\eta d^2,
 \label{eq:app-x-small}
\end{equation}
because $\mu\eta\underline\sigma\le1$ and
$c_\star\eta d\le1/4$.

The forcing in the null recursion satisfies
\begin{align*}
 Q_g:=\overline{C}\eta\delta_t d+\overline{C}\eta^2\overline\sigma\delta_t^2\le \overline{C}\eta d^2(\theta+\theta^2)
 \le\frac\mu8\eta d^2.
\end{align*}
If $g_t\ge d/2$, then
\begin{equation}
 g_{t+1}\le d-\frac\mu4\eta d^2+Q_g
 \le d-c_\star\eta d^2. 
 \label{eq:app-Qgg}
\end{equation}
If $g_t<d/2$, then
\begin{equation}
g_{t+1}\le d/2+Q_g\le3d/4\le d-c_\star\eta d^2. 
 \label{eq:app-Qgg1}
\end{equation}
Taking the maximum of the last four estimates  (\ref{eq:app-Qx-outside1}), (\ref{eq:app-x-small}), (\ref{eq:app-Qgg}) and (\ref{eq:app-Qgg1}) proves
\eqref{eq:app-outside}.

We now prove \eqref{eq:app-inside}. If $R=0$, then $b=0$ and the two master recursions show directly that $\rho_{t+1}=0$ whenever $\rho_t=0$.
Assume henceforth that $R>0$.  From
$\kappa b\le c_\star\underline\sigma$ and
\eqref{eq:app-hierarchy},
\begin{equation*}
 R\le c_{\rm loc}\underline\sigma,\quad
 \delta_t\le aR+b
\le\left(c_\star+\frac1{2KC_\star}\right)\frac R\kappa
 \le\frac{\theta}{\overline{C}}\frac R\kappa.
\end{equation*}
Consequently, uniformly for $0\le\rho_t\le R$, the three positive terms in
\eqref{eq:app-master-x} satisfy
\begin{equation*}
 \begin{split}
 Q_x^{\rm in} &:=\overline{C}\eta\rho_t^2+\overline{C}\eta\overline\sigma\delta_t
+\overline{C}\eta^2\overline\sigma\delta_t^2\\&\le \overline{C}\eta R^2+\overline{C}\eta\overline\sigma
       \frac{\theta R}{\overline{C}\kappa}
       +\overline{C}\eta^2\overline\sigma
       \frac{\theta^2R^2}{\overline{C}^2\kappa^2}\\
 &\le\eta\underline\sigma R
       \left(\overline{C}c_{\rm loc}+\theta+\frac{\theta^2c_{\rm loc}}{\overline{C}}\right)
 \le\frac\mu2\eta\underline\sigma R,
 \end{split}
\end{equation*}
where we used $R\le c_{\rm loc}\underline\sigma$,
$\eta\overline\sigma\le1$, and
$\overline\sigma/\kappa=\underline\sigma$.  The last inequality follows
from the already fixed constant hierarchy.  Since
$x\mapsto(1-\mu\eta\underline\sigma)x$ is increasing,
\[
 x_{t+1}\le(1-\mu\eta\underline\sigma)R+Q_x^{\rm in}
 \le R-\frac\mu2\eta\underline\sigma R\le R.
\]
Similarly,
\begin{equation*}
 \begin{split}
 Q_g^{\rm in}:=\overline{C}\eta\delta_t\rho_t
 +\overline{C}\eta^2\overline\sigma\delta_t^2
 \le \overline{C}\eta\frac{\theta R}{\overline{C}\kappa}R+\overline{C}\eta^2\overline\sigma\frac{\theta^2R^2}{\overline{C}^2\kappa^2}\le\eta R^2\left(\theta+\frac{\theta^2}{\overline{C}}\right)
 \le\frac\mu2\eta R^2.
 \end{split}
\end{equation*}
The function $g\mapsto g-\mu\eta g^2$ is increasing on $[0,R]$ because
$2\mu\eta R\le1$.  Hence
\[
 g_{t+1}\le R-\mu\eta R^2+Q_g^{\rm in}
 \le R-\frac\mu2\eta R^2\le R.
\]
Thus $\rho_{t+1}\le R$, proving \eqref{eq:app-inside}.
\end{proof}

\subsection{Proof of Theorem~\ref{thm:main}}
\label{sec:proof-main}

In this subsection, we prove the main Theorem \ref{thm:main} of this paper.

\begin{proof}[Proof of Theorem~\ref{thm:main}]
By \eqref{eq:delta-bound} and \eqref{eq:app-product-bound},
\begin{equation}
\delta_t\le3\delta_{2k}^{\mathrm{S}}\rho_t+\snorm{\cW_n}.
 \label{eq:app-delta-final}
\end{equation}
To apply Lemma~\ref{lem:app-master}, take
$a=3\delta_{2k}^{\mathrm{S}}$ and $b=\snorm{\cW_n}$.  Let $K,C_\star,c_\star$ be the constants in
Lemma~\ref{lem:app-master} and choose the constants in Theorem \ref{thm:main} so that
\begin{equation*}
 c_1\le c_\star,\quad
 c_2\le\min\left\{\frac{c_\star}{3},
   \frac{c_{\rm loc}}{2KC_\star}\right\},
 \quad c_0\le c_{\rm loc}.
\end{equation*}
With these choices, \eqref{eq:main-conditions} gives
$\eta\overline\sigma\le c_\star$,
$a\le c_\star/\kappa$, and
$\kappa b\le c_\star\underline\sigma$.  Condition \eqref{eq:init-basin}
implies $\rho_0\le c_0\underline\sigma$. The same constants also give $R:=2KC_\star\kappa b\le2KC_\star c_2\underline\sigma
\le c_{\rm loc}\underline\sigma$.  Lemma~\ref{lem:app-master} then gives
inductively
\begin{equation*}
 \rho_t\le\max\{\rho_0,R\}\le c_{\rm loc}\underline\sigma,
 \quad t\ge0.
\end{equation*}
Combining this with \eqref{eq:app-product-bound} proves
\eqref{eq:local-invariance} with $C_{\rm loc}=3c_{\rm loc}$.

To obtain the rate, define 
$\tau:=\inf\{t\ge0:\rho_t\le R\}$, with $\tau=\infty$ if the set is empty.
For every $t<\tau$, the outside part of Lemma~\ref{lem:app-master} gives
$\rho_{t+1}\le\rho_t(1-c_\star\eta\rho_t)$. Since $c_\star\eta\rho_t\le 1/2$, every step with $t+1<\tau$ has positive
$\rho_t,\rho_{t+1}$ and satisfies
\begin{equation*}
 \rho_{t+1}^{-1}
 \ge\frac{1}{\rho_t(1-c_\star\eta\rho_t)}
 \ge\rho_t^{-1}+c_\star\eta.
\end{equation*}
If $\tau=0$, the result is obvious. Otherwise $\rho_0>0$,
and summation over the positive iterates gives, for $t<\tau$,
\[
 \rho_t\le\frac{1}{\rho_0^{-1}+c_\star\eta t}
 \le\frac{c_{\rm loc}/\min\{c_{\rm loc}c_\star,1\}}{\eta t+1/\underline\sigma}.
\]
If $\tau=\infty$, this estimate covers every finite $t$.  If
$\tau<\infty$, Lemma~\ref{lem:app-master} gives $\rho_t\le R=2KC_\star\kappa\snorm{\cW_n}$ for every $t\ge\tau$. Applying \eqref{eq:app-product-bound} in each case gives \eqref{eq:main-rate} for all $t\ge0$ with
\[
 \hat{C}=\max\{3c_{\rm loc}/\min\{c_{\rm loc}c_\star,1\},6KC_\star\}.
\]

For the geometric rate, $k=r$ and \eqref{eq:full-multirank} make every matrix $S_{t,\ell}$ square. Recall that
\[ S_{t,\ell}S_{t,\ell}^*=\Lambda_\ell+A_{t,\ell},\quad \lambda_{\min}(\Lambda_\ell)\ge2\underline\sigma.
\]
The bound $\|A_{t,\ell}\|_2\le c_{\rm loc}\underline\sigma$, together with $c_{\rm loc}\le1$ and Weyl's inequality, gives
\begin{equation}
 \sigma_{\min}(S_{t,\ell})^2
 \ge\underline\sigma,
 \quad
 \|S_{t,\ell}^{-1}\|_2
 \le\underline\sigma^{-1/2}.
 \label{eq:app-S-inverse}
\end{equation}
Since $C_{t,\ell}=S_{t,\ell}T_{t,\ell}^*$, equation
\eqref{eq:app-S-inverse} yields
$\|T_{t,\ell}\|_2
\le\underline\sigma^{-1/2}\|C_{t,\ell}\|_2$.
Maximizing over frequencies gives
\begin{equation}
 g_t=\max_\ell\|T_{t,\ell}T_{t,\ell}^*\|_2
\le\max_\ell\|C_{t,\ell}\|_2^2/\underline\sigma\le x_t^2/\underline\sigma \le x_t.
 \label{eq:app-matched-null}
\end{equation}
The last inequality uses $x_t\le\rho_t\le c_{\rm loc}\underline\sigma$ and
$c_{\rm loc}\le1$. Then 
$\rho_t=\max\{x_t,g_t\}=x_t$.  This conclusion also covers $x_t=0$.
Set $\alpha:=3\delta_{2k}^{\mathrm{S}}$ and $b:=\snorm{\cW_n}$.
Equations \eqref{eq:app-delta-final} and \eqref{eq:app-matched-null} then
give
\begin{equation}
 \delta_t\le\alpha\rho_t+b\le \alpha x_t+b.
 \label{eq:app-matched-delta}
\end{equation}
Insert \eqref{eq:app-matched-delta} into
\eqref{eq:app-master-x}. Using
$(\alpha x_t+b)^2\le 2\alpha^2x_t^2+2b^2$ gives
\begin{align*}
 x_{t+1}
 &\le(1-\mu\eta\underline\sigma)x_t
   +\overline{C}\eta x_t^2+\overline{C}\eta\overline\sigma\alpha x_t
   +\overline{C}\eta\overline\sigma b \notag\\
 &\quad+2\overline{C}\eta^2\overline\sigma\alpha^2x_t^2
   +2\overline{C}\eta^2\overline\sigma b^2.
\end{align*}
The three terms involving $x_t^2$ or $\alpha x_t$ are bounded by
\[
 \overline{C}\eta\underline\sigma x_t
 \{c_{\rm loc}+\kappa\alpha+
       2(\eta\overline\sigma)\alpha^2c_{\rm loc}\}.
\]
Note that by $\kappa\alpha\le c_\star$, $\alpha\le1$ and $\eta\overline\sigma\le1$, \[
\overline C\bigl(c_{\rm loc}+\kappa\alpha+
2(\eta\overline\sigma)\alpha^2c_{\rm loc}\bigr)
\le 3\overline Cc_{\rm loc}+\overline Cc_\star
\le \frac{3\mu}{64}+\frac{\mu}{8}<\frac{\mu}{2}.
\]
Thus
\begin{equation}
 x_{t+1}
 \le(1-\tfrac\mu2\eta\underline\sigma)x_t
   +\overline{C}\eta\overline\sigma b+2\overline{C}\eta^2\overline\sigma b^2.
 \label{eq:app-matched-affine}
\end{equation}

Set $K_m=\overline{C}+2\overline{C}c^2_{\star}$. Since
$\kappa b\le c_{\star}\underline\sigma$ and
$\eta\overline\sigma\le c_{\star}$, the last two terms in
\eqref{eq:app-matched-affine} satisfy
\begin{equation*}
 \overline{C}\eta\overline\sigma b+2\overline{C}\eta^2\overline\sigma b^2
 \le\eta\underline\sigma \kappa b K_m.
\end{equation*}
Consequently, 
\begin{equation}
x_{t+1}\le (1-\tfrac\mu2\eta\underline\sigma)x_t+ K_m \eta\underline\sigma \kappa b. \label{eq:matched-affine-recursion}
\end{equation}
Iterating \eqref{eq:matched-affine-recursion} gives
\begin{align*}
x_t&\le (1-\tfrac\mu2\eta\underline\sigma)^t x_0 + K_m \eta\underline\sigma \kappa b\sum_{j=0}^{t-1}((1-\tfrac\mu2\eta\underline\sigma))^j\nonumber\\&\le (1-\tfrac\mu2\eta\underline\sigma)^t x_0+\frac{2K_m}{\mu}\kappa b.
\end{align*}

Finally, $x_0\le\rho_0\le c_{\rm loc}\underline\sigma$,
$\rho_t\le x_t$, and \eqref{eq:app-product-bound} imply
\eqref{eq:matched-rate}, with $c_{\rm rate}=\mu/2$ and $\hat{C}=6\max\{\frac{2K_m}{\mu},c_{\rm loc}\}$.
\end{proof}

\subsection{Spectral-to-spectral t-RIP and a bound for sub-Gaussian noise}
\label{sec:proof-random}

In this subsection, we first relate the spectral-to-spectral t-RIP constant to the Frobenius t-RIP constant. We then prove Proposition~\ref{cor:subgaussian} by bounding $\snorm{\cW_n}$ under the sub-Gaussian sampling model.

For each integer $s\ge1$, define the Frobenius t-RIP constant by
\begin{equation}
 \delta_s^F=\sup_{\substack{0\ne\cH\in\R^{d_1\times d_2\times d_3}\\\trank(\cH)\le s}}
 \frac{|\langle\cH,(\cM_n-\Idop)(\cH)\rangle|}{\|\cH\|_F^2}.
 \label{eq:app-FRIP}
\end{equation}

The following comparison extends the matrix estimate in \cite[Lemma~7.3]{stoger2021small} and the t-symmetric tensor estimate in \cite[Lemma~G.2]{karnik2025implicit} to asymmetric tensors.

\begin{lemma}[Frobenius t-RIP implies spectral-to-spectral t-RIP]
\label{lem:app-rip-conversion}
For every integer $s\ge1$,
\begin{equation}
 \delta_s^{\mathrm{S}}\le \sqrt{s d_3}\,\delta_{s+1}^F.
 \label{eq:app-rip-conversion}
\end{equation}
\end{lemma}

\begin{proof}
Let $\cB=\cM_n-\Idop$, which is self-adjoint for the real Frobenius inner product by \eqref{eq:normal-noise}. For nonzero real tensors $\cH,\cY$ with $\trank(\cH)\le s$ and $\trank(\cY)\le1$, apply \eqref{eq:app-FRIP} to $\cH_0+\cY_0$ and $\cH_0-\cY_0$, where $\cH_0=\cH/\|\cH\|_F$ and $\cY_0=\cY/\|\cY\|_F$. Both sums have tubal rank at most $s+1$, and the bound also holds if either sum is zero. By self-adjointness and the parallelogram identity,
\begin{align*}
 4|\langle\cY_0,\cB(\cH_0)\rangle|
 &=\left|\langle\cH_0+\cY_0,\cB(\cH_0+\cY_0)\rangle
 -\langle\cH_0-\cY_0,\cB(\cH_0-\cY_0)\rangle\right|\\
 &\le\delta_{s+1}^F
 \bigl(\|\cH_0+\cY_0\|_F^2+\|\cH_0-\cY_0\|_F^2\bigr)
 =4\delta_{s+1}^F.
\end{align*}
Consequently,
\begin{equation}
 |\langle\cY,\cB(\cH)\rangle|
 \le \delta_{s+1}^F\|\cY\|_F\|\cH\|_F.
 \label{eq:app-polarization}
\end{equation}

Fix a real $\cH$ of tubal rank at most $s$, write $\cV=\cB(\cH)$, and fix a frequency $\ell$. At a self-conjugate frequency ($\ell=1$, or $\ell=d_3/2+1$ for even $d_3$), $\widehat V^{(\ell)}$ is real. Choose real unit singular vectors $u,v$ such that $u^*\widehat V^{(\ell)}v=\|\widehat V^{(\ell)}\|_2$. Define $\cY$ by  $\widehat Y^{(\ell)}=uv^*$ with every other slice zero. Then $\|\cY\|_F=d_3^{-1/2}$ and
$|\langle\cY,\cV\rangle|=d_3^{-1}
\|\widehat V^{(\ell)}\|_2$.

At a paired frequency, choose complex unit vectors $u,v$ such that $z=u^*\widehat V^{(\ell)}v$ satisfies
$|z|=\|\widehat V^{(\ell)}\|_2$. If this norm is zero, the desired slice bound is immediate.
For $z\ne0$, let $\phi=\arg z$ and define the Fourier slices of a test tensor by
\begin{equation*}
 \widehat Y^{(\ell)}=e^{i\phi}uv^*,\quad
 \widehat Y^{(d_3-\ell+2)}=\overline{\widehat Y^{(\ell)}},
\end{equation*}
with every other slice zero. This collection is conjugate symmetric, so $\cY$ is real, and every nonzero slice has rank one.  Parseval gives $\|\cY\|_F=\sqrt{2/d_3}$. Using conjugate symmetry once more,
\begin{equation*}
 \langle\cY,\cV\rangle
 =\frac{2}{d_3}\operatorname{Re}(e^{-i\phi}z)
 =\frac{2}{d_3}|z|.
\end{equation*}

Substituting these test tensors into \eqref{eq:app-polarization} gives
\begin{equation*}
 \|\widehat V^{(\ell)}\|_2
 \le \delta_{s+1}^F\|\cH\|_F
 \begin{cases}
  \sqrt{d_3}, & \ell\text{ is self-conjugate},\\
  \sqrt{d_3/2}, & \ell\text{ belongs to a conjugate pair}.
 \end{cases}
\end{equation*}
Finally, $\|\cH\|_F\le\sqrt{s}\snorm{\cH}$ by Parseval and the slice-rank bound.

The maximum over frequencies followed by the supremum over real test inputs gives \eqref{eq:app-rip-conversion}.
\end{proof}

\begin{proof}[Proof of Proposition~\ref{cor:subgaussian}]

Fix a frequency $\ell$ and complex unit vectors $u\in\mathbb C^{d_1}$ and $v\in\mathbb C^{d_2}$. Write
\[
 \xi_i:=\varepsilon_i u^*\widehat A_i^{(\ell)}v.
\]
The $\xi_i$ are independent across sample pairs and centered by the independence of $\varepsilon_i$ and $\cA_i$ within each pair.
The coefficient of $(\cA_i)_{jkh}$ in $u^*\widehat A_i^{(\ell)}v$ is $\overline u_j v_k(F_{d_3})_{\ell h}$. The squared moduli of these coefficients sum to $d_3$ since $u$ and $v$ are unit vectors and the Fourier entries have unit modulus. The sub-Gaussian sum bound and the product bound for Orlicz norms give

\[
 \|u^*\widehat A_i^{(\ell)}v\|_{\psi_2}\le C_{\mathrm{sg}}K\sqrt{d_3},
 \quad
 \|\xi_i\|_{\psi_1}\le C_{\mathrm{sg}}K\sigma\sqrt{d_3}.
\]

Apply the sub-exponential Bernstein inequality \cite[Section~2.8]{vershynin2018high} to the real and imaginary parts of $n^{-1}\sum_i\xi_i$. Since $|z|\le\sqrt 2\max\{|\Re z|,|\Im z|\}$, there is a constant $C_B$ depending only on $K$ such that, for every $\tau>0$,
\begin{equation}
 \Pr\!\left\{
 |u^*\widehat W_n^{(\ell)}v|>
 C_B\sigma\left(\sqrt{\frac{d_3\tau}{n}}
 +\frac{\sqrt{d_3}\tau}{n}\right)\right\}
 \le4e^{-\tau}.
 \label{eq:app-fixed-noise}
\end{equation}

Let $\mathcal N_1$ and $\mathcal N_2$ be $1/4$-nets of the complex unit spheres in $\mathbb C^{d_1}$ and $\mathbb C^{d_2}$, respectively.  Viewing $\mathbb C^{d_j}$ as $\mathbb R^{2d_j}$, the standard covering-number bound
gives $|\mathcal N_1|\le9^{2d_1}$ and $|\mathcal N_2|\le9^{2d_2}$. Then for every complex matrix $M\in\mathbb C^{d_1\times d_2}$, we have $$\|M\|_2\le 2\max_{\substack{u_0\in\mathcal N_1\\v_0\in\mathcal N_2}} |u_0^*Mv_0|.$$ Indeed, choose unit vectors $u,v$ attaining the operator norm and net points $u_0,v_0$ satisfying
$\|u-u_0\|_2\le1/4$ and $\|v-v_0\|_2\le1/4$.  Then
\begin{align*}
 \|M\|_2
 =|u^*Mv|
 &\le
 |u_0^*Mv_0|
 +|(u-u_0)^*Mv|
 +|u_0^*M(v-v_0)|\\
 &\le
 |u_0^*Mv_0|+\frac12\|M\|_2.
\end{align*}
Set $\tau_0:=2(d_1+d_2)\log9+\log\left(\frac{4d_3}{\zeta}\right)$. Applying \eqref{eq:app-fixed-noise} to every pair
$(u_0,v_0)\in\mathcal N_1\times\mathcal N_2$ and taking a union bound over $\ell\in[d_3]$ gives a total failure probability of at most
\[
 4d_3|\mathcal N_1||\mathcal N_2|e^{-\tau_0}
 \le
 4d_3\,9^{2(d_1+d_2)}
 \frac{\zeta}{4d_3\,9^{2(d_1+d_2)}}
 =\zeta.
\]
Define $D_\zeta :=d_1+d_2+\log\left(\frac{d_3}{\zeta}\right)$. Since $\tau_0\le 5\log 3 D_\zeta$, with probability at least
$1-\zeta$,
\begin{equation*}
 \max_{\ell\in[d_3]}
 \|\widehat W_n^{(\ell)}\|_2
 \le
 10\log3 C_B\sigma
 \left[
 \sqrt{\frac{d_3D_\zeta}{n}}
 +\frac{\sqrt{d_3}D_\zeta}{n}
 \right].
\end{equation*}

By hypothesis $n\ge \bar{C} D_\zeta$, so the second term is bounded by a constant multiple of the first. Taking $\bar{C}\ge1$ gives
\begin{equation}
 \snorm{\cW_n} =
 \max_{\ell\in[d_3]}
 \|\widehat W_n^{(\ell)}\|_2
 \le
 20\log3 C_B\sigma
 \sqrt{\frac{d_3D_\zeta}{n}}.
 \label{eq:noise-scale-proof}
\end{equation}

Now impose the additional sample bound \eqref{eq:subgaussian-samples}.
Choose $C_K$ sufficiently large that $C_K\ge\left(\frac{20\log3 C_B}{c_2}\right)^2$.
Then \eqref{eq:noise-scale-proof} yields
\[\kappa\snorm{\cW_n} \le c_2\underline\sigma.\]
Therefore, the noise condition in \eqref{eq:main-conditions} holds with probability at least $1-\zeta$.

\end{proof}

\subsection{Proof of Proposition \ref{prop:init}}
\label{subpro}
\begin{proof}
We first show that the truncated t-SVD factors can be real tensors. Specifically, use a real SVD on each self-conjugate frequency. And for each other conjugate pair, choose a truncated SVD on one slice and use its complex conjugate on the other. The factors and the slice-wise square roots of the diagonal singular value matrices then have conjugate-symmetric Fourier slices. Their inverse FFTs are real. 

Fix a Fourier frequency $\ell$ and abbreviate
\[
Y:=\widehat Y^{(\ell)},\quad
Y_k:=\widehat Y_k^{(\ell)},\quad
X:=\widehat X^{\star(\ell)},\quad
N:=\widehat N^{(\ell)}=Y-X.
\]
By construction, $\rank(X)=r_\ell\le r\le k.$

For any matrix $H\in\C^{d_1\times d_2}$, define $D(H):=\begin{bmatrix}0&H\\ H^*&0\end{bmatrix}$. Let $H=P\Sigma Q^*$ be a compact singular value decomposition, where $\Sigma=\diag(\sigma_1,\ldots,\sigma_s)$ contains the positive singular values. We use the empty decomposition if $H=0$. Define
\[
W_+:=\frac{1}{\sqrt{2}}
\begin{bmatrix}
P\\
Q
\end{bmatrix},
\quad
W_-:=\frac{1}{\sqrt{2}}
\begin{bmatrix}
P\\
-Q
\end{bmatrix}.
\]
Direct multiplication gives $D(H)W_+=W_+\Sigma$ and $D(H)W_-=-W_-\Sigma$. Since $W_+^*W_+=W_-^*W_-=I_s$ and $W_+^*W_-=0$, the nonzero eigenvalues of $D(H)$ are $\sigma_1,\ldots,\sigma_s,-\sigma_1,\ldots,-\sigma_s$, with the positive eigenspace spanned by the columns of $W_+$.  Consequently,
\[
D(H)_+=W_+\Sigma W_+^*
=
\frac12
\begin{bmatrix}
P\Sigma P^*&P\Sigma Q^*\\
Q\Sigma P^*&Q\Sigma Q^*
\end{bmatrix},
\]
where $D(H)_+$ denotes the orthogonal projection of $D(H)$ onto the
positive-semidefinite cone.

The balanced square-root factors of $\cY_k$ and the definition of $\cM_+$ give
\begin{equation}
 \widehat Z_0^{(\ell)}\widehat Z_0^{(\ell)*}
 =2D(\widehat Y_k^{(\ell)})_+,
 \quad
 \widehat M_+^{(\ell)}=2D(\widehat X^{\star(\ell)})_+.
 \label{eq:init-dilation}
\end{equation}

Projection onto the positive-semidefinite cone is firmly nonexpansive in the Frobenius norm \cite[Proposition~4.8]{bauschke2017convex}. Higham \cite{higham1988nearest} gives the corresponding projection formula for real symmetric matrices. Thus, for Hermitian matrices $A$ and $B$,

\[
 \|A_+-B_+\|_F^2
 \le
 \langle A_+-B_+,A-B\rangle_F
 \le
 \|A_+-B_+\|_F\|A-B\|_F,
\]
and hence $\|A_+-B_+\|_F\le \|A-B\|_F$.

Since $\rank(X)\le k$, the truncated SVD satisfies $\|Y-Y_k\|_F\le\|Y-X\|_F$. Hence $\|Y_k-X\|_F\le2\|N\|_F$. Combining this with $\|D(H)\|_F=\sqrt2\|H\|_F$ gives
\begin{align*}
\left\|
\widehat Z_0^{(\ell)}
\widehat Z_0^{(\ell)*}
-
\widehat M_+^{(\ell)}
\right\|_2
&=
2\left\|D(Y_k)_+-D(X)_+\right\|_2
\le
2\left\|D(Y_k)_+-D(X)_+\right\|_F
\notag\\
&\le
2\left\|D(Y_k)-D(X)\right\|_F
=2\left\|D(Y_k-X)\right\|_F\notag\\& 
= 2\sqrt{2}\|Y_k-X\|_F \le 4\sqrt{2}\|N\|_F=4\sqrt{2}
\left\|\widehat N^{(\ell)}\right\|_F.
\end{align*}

Taking the maximum over the Fourier slices gives 
\begin{align*}
\snorm{
\cZ_0\tprod\cZ_0^{\ttran}-\cM_+
}
&=
\max_{\ell\in[d_3]}
\left\|
\widehat Z_0^{(\ell)}
\widehat Z_0^{(\ell)*}
-
\widehat M_+^{(\ell)}
\right\|_2
\le
4\sqrt{2}
\max_{\ell\in[d_3]}
 \left\|\widehat N^{(\ell)}\right\|_F.
\end{align*}
\end{proof}

\subsection{Numerical validation}
\label{subsec:noisy-numerical}

We show the convergence result of factorized gradient decent for low-tubal-rank tensor sensing under overparameterized and exactly parameterized factorizations. The observations follow the Gaussian tensor sensing model $y_i=\langle \cA_i,\cX^\star\rangle+\xi_i$, $i=1,\ldots,n$, where the entries of each sensing tensor $\cA_i$ are independent standard Gaussian random variables and $\xi_i\sim\mathcal{N}(0,\sigma^2)$.  We set $d_1=d_2=50$, $d_3=r=3$, $n=3000$, $\sigma=0.05$ and $\zeta=0.05$. We set the nonzero singular values of each slice $(\hat{X}^\star)^{(\ell)}$ as $(4,3,2)$. Consequently, the condition number is $\kappa=2$. FGD is run for $1000$ iterations with step size $\eta=0.1$. Let $\cX_{0}$ be the initialization. Then we set $\hat{X}_0^{\ell}$
as the rank-$k$ truncated SVD of $\hat{Y}_0^{\ell}$, where $\cY=\frac{1}{n}\sum_{i=1}^{n}y_i\cA_i$. In the overparameterized experiment, the factor width is $k=4>r$. In the exactly parameterized experiment, we set $k=r=3$. We report the product error $\mathcal{E}_t:=\snorm{
\cL_t\tprod\cR_t^{\ttran}-\cX^\star
}$, together with two block error $x_t$ and $g_t$, where we recall $x_t,g_t$ in (\ref{eq:app-rho}). The dashed horizontal line represents the statistical reference scale $4\varepsilon_{\mathrm{stat}}=4\kappa\sigma
\sqrt{\frac{d_3\bigl(d_1+d_2+\log(d_3/\zeta)\bigr)}{n}}\approx 1.291\times10^{-1}$.

\begin{figure}[t]
    \centering
    \includegraphics[width=\textwidth]
    {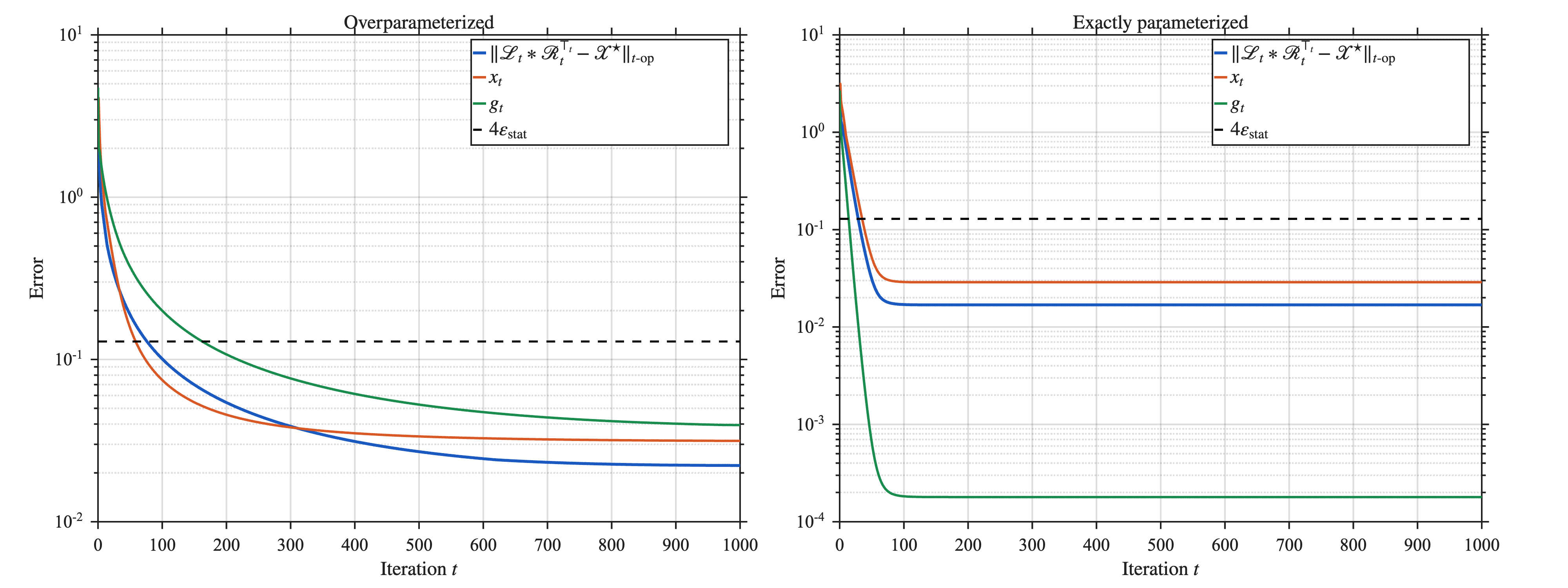}
    \caption{Convergence behavior of FGD for noisy tensor sensing.
    \textnormal{(a)} Overparameterized factorization with $k=4>r=3$.
    \textnormal{(b)} Exactly parameterized factorization with $k=r=3$.
    The blue, orange, and green curves represent the product error $\mathcal{E}_t:=\snorm{
\cL_t\tprod\cR_t^{\ttran}-\cX^\star
}$, the block error $x_t$, and $g_t$ respectively, where we recall $x_t,g_t$ in (\ref{eq:app-rho}). The black dashed line denotes statistical reference scale $4\varepsilon_{\mathrm{stat}}$.}
\label{fig:noisy-two-case}
\end{figure}

As shown in Fig.~\ref{fig:noisy-two-case}(a), in the overparameterized case, $x_t$ converges linearly to the statistical error $4\varepsilon_{\mathrm{stat}}$, while $g_t$ and $\mathcal{E}_t$ converge sublinearly to the statistical error. As shown in Fig.~\ref{fig:noisy-two-case}(b), in the exact-parameter case, $x_t$, $g_t$, and $\mathcal{E}_t$ converge linearly to the statistical error. This verifies the conclusion of our theorem.

\section{Conclusion}
In the paper, we analyzes the local convergence rate of the factorized gradient descent for overparameterized low-tubal-rank tensor sensing. We show that, under a sufficiently close initialization,
FGD achieves a t-spectral-norm reconstruction error $\snorm{\cL_t\tprod\cR_t^{\ttran}-\cX^\star}$  of sublinear order $O((\eta t+1/\underline{\sigma})^{-1})$ until the statistical error is reached. Moreover, an overparameterized population trajectory attains the \(\Theta(1/t)\) rate. In particular, by decomposing the iterate into positive, negative, and null spectral subspaces, we clarified the influence of each subspace on the convergence rate, with the last subspace playing a decisive role. In addition, we provide an estimate of the statistic error and a sufficient sample size condition under which it holds.

\section*{Acknowledgments} During the preparation of this work, the authors used OpenAI Codex (GPT-6.2 Astra) and Deepseek (‌V4-Flash) for language editing and improving the exposition of proofs. After using this tool, the authors reviewed and edited the content as needed and take full responsibility for the content of the publication.



\begingroup
\small
\bibliographystyle{plain}
\bibliography{references}
\endgroup
\end{document}